\documentclass{amsart}
\usepackage[english]{babel}
\usepackage[letterpaper,top=2cm,bottom=2cm,left=3cm,right=3cm,marginparwidth=1.75cm]{geometry}
\usepackage{graphicx}
\usepackage[colorlinks=true, allcolors=blue]{hyperref}
\usepackage{amsmath, amssymb, amsfonts, amsthm,mathrsfs,comment,color,cleveref,mathtools}
\usepackage{hyperref}
\usepackage[mathcal]{euscript}
\usepackage[all]{xy}
\usepackage{tikz-cd}
\usepackage{enumitem}
\usepackage{colonequals}
\usepackage[new]{old-arrows}
\usepackage{xr}

\newcommand{\A}{{\bf A}}

\newcommand{\F}{{\bf F}}

\newcommand{\N}{{\bf N}}
\newcommand{\R}{{\bf R}}

\newcommand{\Z}{{\bf Z}}

\newcommand{\sD}{{\mathsf{D}}}

\newcommand{\sR}{{\mathsf{R}}}

\newcommand{\cO}{\mathcal{O}}

\DeclareMathOperator{\Tot}{Tot}

\newcommand{\simto}{\xrightarrow{ \hspace{2.3pt} \raisebox{-0.5ex}[0ex][0ex]{$\sim$} \hspace{2.3pt} } }

\renewcommand{\to}{\longrightarrow}
\renewcommand{\hookrightarrow}{\longhookrightarrow}
\renewcommand{\gets}{\longleftarrow}

\newcommand{\an}{\mr{an}}

\newcommand{\crys}{\mathrm{crys}}

\newcommand{\dR}{\mathrm{dR}}
\newcommand{\DM}{{Deligne--Mumford }}

\newcommand{\et}{\text{\rm \'et}}

\newcommand{\ets}{{\et /}}

\newcommand{\mc}{\mathcal}

\newcommand{\mf}{\mathfrak}

\newcommand{\mr}{\mathrm}

\newcommand{\op}{\mathrm{op}}
\newcommand{\ov}{\overline}

\newcommand{\RGamma}{\sR\Gamma}

\newcommand{\rig}{\mathrm{rig}}
\newcommand{\Sch}{\operatorname{Sch}}

\newcommand{\Spa}{\mathop{\mathrm{Spa}}\nolimits}
\newcommand{\Spec}{\mathop{\mathrm{Spec}}\nolimits}

\newcommand{\Spf}{\mathop{\mathrm{Spf}}\nolimits}

\newcommand{\Tag}[1]{\href{https://stacks.math.columbia.edu/tag/#1}{Tag #1}}

\newcommand{\tube}[1]{]#1[}

\let \H \relax
\DeclareMathOperator{\H}{H}

\newcommand{\CFG}{\operatorname{CFG}}
\newcommand{\HOM}{\operatorname{HOM}}
\newcommand{\PSh}{\operatorname{PSh}}

\newcommand{\B}{\mathbb B}

\newtheorem{thm}{Theorem}[section]
\newtheorem{claim}[thm]{Claim}

\newtheorem{cor}[thm]{Corollary}
\newtheorem{lem}[thm]{Lemma}
\newtheorem{lemma}[thm]{Lemma}
\newtheorem{lemmadefinition}[thm]{Lemma/Definition}
\newtheorem{prop}[thm]{Proposition}
\newtheorem{ques}[thm]{Question}

\theoremstyle{definition}

\newtheorem{const}[thm]{Construction}

\newtheorem*{convention*}{Convention and Notation}
\newtheorem*{acknowledgments*}{Acknowledgments}
\newtheorem{defn}[thm]{Definition}

\newtheorem{rem}[thm]{Remark}
\newtheorem{remark}[thm]{Remark}

\makeatletter
  
  \@addtoreset{equation}{section}
\makeatother

\newcommand{\be}{\begin{eqnarray*}}
\newcommand{\ee}{\end{eqnarray*}}
\newcommand{\ben}{\begin{eqnarray}}
\newcommand{\een}{\end{eqnarray}}
\newcommand{\bi}{\begin{itemize}}
\newcommand{\ei}{\end{itemize}}
\newcommand{\bn}{\begin{enumerate}}
\newcommand{\en}{\end{enumerate}}
\newcommand{\bx}{\begin{eqnarray*}\begin{xy}\xymatrix}
\newcommand{\ex}{\end{xy}\end{eqnarray*}}
\newcommand{\bxy}{\begin{xy}\xymatrix}
\newcommand{\exy}{\end{xy}}
\newcommand{\bq}{\begin{ques}}
\newcommand{\eq}{\end{ques}}

\DeclareMathOperator{\Hom}{Hom}

\makeatletter
\renewcommand*\env@matrix[1][*\c@MaxMatrixCols c]{%
	\hskip -\arraycolsep
	\let\@ifnextchar\new@ifnextchar
	\array{#1}}
\makeatother

\makeatletter
\newcommand{\subsectionnotoc}[1]{%
  \@startsection{subsection}{1001}%
    {\z@}{.5\linespacing\@plus.7\linespacing}{-.5em}%
    {\normalfont\bfseries}{#1}%
}
\makeatother

\title[]{Notes on crystalline and rigid cohomology of Deligne--Mumford stacks}

\author[H.~Kato]{Hiroki Kato}
\address{Institut des Hautes \'Etudes Scientifiques, 35 Route de Chartres, 91440, Bures sur Yvette, France}
\email{hiroki@ihes.fr}

\author[D.~Takeuchi]{Daichi Takeuchi}
\address{Department of Mathematics,
Institute of Science Tokyo,
2-12-1 Ookayama, Meguro-ku, Tokyo, 152-8551, Japan}
\email{daichi.takeuchi4@gmail.com}

\begin{document}
\begin{abstract}
Although one can formally extend crystalline and rigid cohomology to Deligne--Mumford stacks by \'etale descent, some expected properties do not seem to follow formally from the corresponding results for schemes. Among such is the rational comparison between these two cohomology theories for smooth proper Deligne--Mumford stacks. We establish it under certain  assumptions by showing an \'etale descent property for certain overconvergent de Rham cohomology of the Berthelot tube. In our forthcoming work with Eamon Quinlan-Gallego, this result will be used to study the Bernstein--Sato roots of quasi-homogeneous polynomials. 

\end{abstract}

\subjclass[2020]{14F30}
\keywords{Crystalline cohomology, rigid cohomology, Deligne--Mumford stacks, \'etale descent}
 
\maketitle

\tableofcontents

\section*{Introduction}
The crystalline and rigid cohomology theories developed by Berthelot \cite{Berthelot1974,Berthelot1986} are both $p$-adic cohomology theories on varieties in characteristic $p$. 
Working over a perfect field $k$ of characteristic $p$, the former takes values in modules over the ring of Witt vectors $W(k)$, compares to de Rham cohomology after (derived) reduction modulo $p$, and behaves well for smooth proper varieties, but not for open or singular varieties. Rigid cohomology is designed to remedy the pathology of crystalline cohomology for open or/and singular varieties. It takes values in vector spaces over the fraction field $K:=W(k)[1/p]$ and behaves similarly to $\ell$-adic cohomology for $\ell\ne p$: for instance, finiteness is proved by Berthelot \cite{Ber97}. Moreover, for smooth proper varieties, it compares to crystalline cohomology with $p$ inverted as shown in \cite{Ber97}. 

In this article, we investigate the crystalline and rigid cohomology of Deligne--Mumford stacks. Since the both theories are known to satisfy \'etale cohomological descent (see \cite{ChiarellottoTsuzuki2003} for rigid cohomology), they naturally extend to Deligne--Mumford stacks. 
More precisely, let $\mc X$ be a smooth separated \DM stack
of finite type over $k$, and choose an \'etale surjective morphism
$U\to\mc X$ from a separated $k$-scheme $U$ of finite type.
Let $U(\bullet)$ denote the associated \v{C}ech nerve, so that
$U(n)$ is the $(n+1)$-fold fiber product of $U$ over $\mc X$.
One can then define the rigid cohomology of $\mc X$ by
\[
    \RGamma_\rig(\mc X/K)
    := \lim_{[n]\in\Delta}\RGamma_\rig(U(n)/K),
\]
where the limit is taken in the derived $\infty$-category
$\mc D(K)$.
By \'etale cohomological descent, this definition is independent
of the choice of $U$. 
The crystalline cohomology of $\mc X$ can be defined similarly. 
Many properties of these cohomology theories for schemes carry over to \DM stacks by descent. However, 
the comparison between crystalline and rigid cohomology for smooth proper varieties does not seem to formally extend to smooth proper Deligne--Mumford stacks. For instance, even when $\mc X$ is proper, it is only in very special
cases that $U$ can be chosen to be proper as well, and the two cohomology theories usually do not agree on open varieties. The aim of this article is to establish such a comparison isomorphism for a reasonably wide class of Deligne--Mumford stacks.

\begin{thm}[{\Cref{restate main thm}}]\label{main thm}
    Let $X$ be a smooth proper Deligne--Mumford stack over a perfect field $k$ of characteristic $p>0$. Assume that $X$ admits an immersion into a proper Deligne--Mumford stack over the ring of Witt vectors $W(k)$ that is smooth on a neighborhood of the image of $X$. Then there exists a canonical quasi-isomorphism
    \begin{equation*}
        \RGamma_\rig(X/K)\simeq \RGamma_\crys(X/W(k))[1/p].
    \end{equation*}
\end{thm}

To prove the theorem, we compare the left hand side with the Berthelot-style definition of rigid cohomology (\Cref{abstract defn equals Berthlots}). Namely, we describe $\RGamma_\rig(X/K)$ as the cohomology with coefficients in the de Rham complex (here overconvergence is an empty condition as $X$ is proper) on the Berthelot tube attached to a chosen embedding into a proper Delinge--Mumford stack $P$ over $W(k)$ as in the assumption of the theorem. This essentially amounts to extending, to a Deligne--Mumford setting, the comparison isomorphism, due to Grosse-Kl\"onne \cite[Theorem 3.2]{GK00}, between de Rham cohomology and overconvergent de Rham cohomology for (partially) proper rigid spaces. Instead of introducing a version of Deligne--Mumford stacks for rigid spaces and prove this comparison, we restrict ourselves to the case of Berthelot tubes and formulate and prove this comparison theorem on the \'etale site of the chosen Deligne--Mumford stack $P$ over $W(k)$ (see \Cref{etale descent with coefficients} for details). Once we have compared the left hand side with the Berthelot-style definition, it is straight-forward to compare it with crystalline cohomology since one can now work \'etale locally on $P$. 

This comparison theorem will be an important technical input for our future work \cite{KQGT} with Quinlan-Gallego, where we will give an application of $p$-adic cohomology theories to the theory of Bernstein--Sato roots in positive characteristic. In loc.\ cit., we will use the comparison theorem for a hypersurface in a weighted projective space to investigate the relationship between the slope zero component of rigid cohomology and $\F_p$-\'etale cohomology, and to study the Bernstein--Sato roots of quasi-homogeneous polynomials. 

\subsectionnotoc{On possible alternative approaches using recent developments}

It has been observed that various cohomology theories can be realized as the coherent cohomology of certain stacks. For a separated $k$-scheme $X$ of finite type, Qin constructs the relative arithmetic de Rham stack $X^{\mr{arith}/K}$ (as a Gelfand stack in the sense in \cite{anschütz2026analyticrhamstacksfarguesfontaine}) and establishes a canonical isomorphism
\[
    \RGamma(X^{\mr{arith}/K},\mc O)
    \simeq \RGamma_\rig(X/K)
\]
in \cite[Theorem 1.3.6]{Qin2026}. For an analogous description of crystalline cohomology, see \cite[Remark 2.5.12]{BhattNotes}.
 While it would be interesting to understand the comparison
isomorphism in \Cref{main thm} in terms of the geometry of these auxiliary stacks, we do not see how the stacky approach
would simplify its proof.
We have therefore chosen to work with the classical constructions to keep our argument as self-contained and concrete as possible.

As another possible direction, the recent theory of non-$\A^1$-invariant motives and $\A^1$-colocalization by Annala--Hoyois--Iwasa \cite{AHI} (especially \cite[Proposition 6.21]{AHI}) might be useful to prove \Cref{main thm}.  However, this approach seems to require the generalization of their main theorem, \cite[Theorem 1.1]{AHI}, to smooth proper Deligne--Mumford stacks, and the authors do not know how accessible it is. 

\subsectionnotoc{Convention}
Concerning the totalization of a simplicial diagram of complexes, we follow the sign convention on complexes in \cite[Chapter 0.3]{BBMDieuII}, \cite{Sai03}. Especially, for a naive double complex $K^{\bullet,\bullet}$ (i.e., the differentials commute with each other), we define the associated chain complex $K^\bullet$ to be $K^n=\bigoplus_{i+j=n}K^{i,j}$ with differentials $d^n\colon K^n\to K^{n+1}$ given by the sum of the maps $K^{i,j}\to K^{i,j+1}$ with sign $(-1)^i$ and the maps $K^{i,j}\to K^{i+1,j}$. 
\begin{defn}\label{defn: totalization}
    Let $\mc A$ be an abelian category and  $(K(n)^\bullet)_{n\in\Delta}$ be a cosimplicial diagram of chain complexes valued in $\mc A$. Assume that it is uniformly bounded below, i.e., that there is an integer $a$ such that $K(n)^m=0$ for any $m<a$ and $n\in\Delta$. Its \emph{totalization} $\Tot_{n\in\Delta}K(n)^\bullet$ is the chain complex defined as follows. Let $d_j=d_j(i)\colon K(i-1)^\bullet\to K(i)^\bullet$ for $j=0,1,\ldots,i$ denote the map attached to the face map $\{0,1,\ldots,i-1\}\to \{0,1,\ldots,i\}$ sending $a< j$ to $a$ and $a\ge j$ to $a+1$. 
    Consider the diagram 
    \begin{equation*}
        0\to K(0)^\bullet\to K(1)^\bullet\to K(2)^\bullet\to\cdots
    \end{equation*}
    with $K{(i-1)}^\bullet\to K(i)^\bullet$ given by the alternating sum $\sum_{j=0}^i(-1)^jd_j(i)$. This gives us a naive double complex. We define $\Tot_{n\in\Delta}K(n)^\bullet$ to be the resulting simple chain complex. 
\end{defn}

\subsectionnotoc{Acknowledgment}
The authors would like to thank Tomoyuki Abe and Dustin Clausen for helpful discussions and comments. The work of Kato was supported by a grant from the Simon Foundation. The work of Takeuchi was supported by JSPS KAKENHI Grant Number JP25KJ0122. 

\subsectionnotoc{AI disclosure}

During the preparation of the manuscript, the authors used ChatGPT (GPT-6.3 Astra) mainly to 
search for relevant references, and also discussed some previously known mathematical results with it. The latter led us to improve the presentation of \Cref{limit of cosimplicial diagram is totalization}.

\section{Preliminaries on stacks}\label{sec: stacks}
\subsection{Generalities on stacks}
Our main references for the theory of stacks are \cite{Ols16} or \cite{StacksProject}.

Let $C$ be a category. A \emph{fibered category} over $C$ is a reformulation of a (pseudo-)functor from  $C^{\rm op}$ to the 2-category of categories. Concretely, it consists of a category $\mathcal X$ equipped with a functor $\pi_{\mc X}\colon\mathcal X \to C$ satisfying certain conditions \cite[Definition~3.1.3(i)]{Ols16}. For each object $X$ of $C$, we denote by $\mathcal X(X)$ the corresponding fiber category. For every morphism $f\colon X \to Y$ in $C$, there is an associated pullback functor 
\[f^\ast\colon \mc X(Y)\to \mc X(X), 
\]
which is unique up to unique isomorphism. 

In this paper, we mainly need a  fibered category whose fibers are groupoids. A \emph{category fibered in groupoids} over $C$ is a fibered category $\mc X$ such that, for every object $X$ of $C$, the fiber category $\mc X(X)$ is a groupoid. 

\subsubsection{The groupoid of homomorphisms}
 For two categories fibered in groupoids  $\mc X$ and $\mc Y$ over $C$, the category  $\HOM_{/C}(\mc X,\mc Y)$ is defined as follows. An object is a functor  $\mc X \to \mc Y$ such that the diagram 
\[
\xymatrix{
\mc X \ar[dr]_-{\pi_{\mc X}}\ar[rr]&& \mc Y\ar[dl]^-{\pi_{\mc Y}}\\
&C&
}
\]
commutes. Given two such functors $F_1$ and $F_2$, a morphism $F_1\to F_2$ in $\HOM_{/C}(\mc X,\mc Y)$ is a natural transformation $\sigma\colon F_1\to F_2$ such that, for every object $x\in\mathcal X$, the induced morphism
\[
\sigma_x\colon F_1(x)\to F_2(x)
\]
is a morphism in the fiber category $\mathcal Y(\pi_{\mc X}(x))$. Equivalently, the structure functor $\pi_{\mc Y}\colon\mathcal Y\to C$ 
maps $\sigma_x$ to the identity morphism of the object $\pi_{\mc X}(x)$ of $C$. 

Since each fiber category of $\mathcal Y$ is a groupoid, every such natural transformation is automatically invertible. Therefore, $\HOM_{/C}(\mathcal X,\mathcal Y)$ is a groupoid.

Given three categories fibered in groupoids $\mathcal X$, $\mathcal Y$, and $\mathcal Z$ over $C$, composition of functors induces a functor
\[
\HOM_{/C}(\mc Y,\mc Z)\times \HOM_{/C}(\mc X,\mc Y)\to \HOM_{/C}(\mc X,\mc Z). 
\]
With these composition functors, the collection of categories fibered in groupoids over $C$ forms a strict $2$-category, which we denote by $\CFG_{/C}$. We refer to objects and morphisms of $\HOM_{/C}(\mathcal X,\mathcal Y)$ as \emph{$1$-morphisms} and \emph{$2$-morphisms}, respectively. 
Since $\HOM_{/C}(\mathcal X,\mathcal Y)$ is a groupoid for every $\mc X$ and $\mc Y$, the $2$-category $\CFG_{/C}$ is a $(2,1)$-category.

\subsubsection{Fibered categories associated with presheaves}

Let $\PSh(C)$ denote the category of presheaves on $C$, that is, the category of functors 
\[
C^{\mathrm{op}}\to {\rm Sets}, 
\]
whose morphisms are natural transformations. We regard $\PSh(C)$ as a strict $2$-category by viewing each Hom-set as a category with only identity morphisms. 
We recall that there is a canonical fully faithful functor 
\[
\PSh(C)\to \CFG_{/C}. 
\]
Let $P$ be a presheaf on $C$. We define an associated category fibered in groupoids $\mc P$ as follows. The objects of $\mathcal P$ are pairs $(X,x)$, where $X$ is an object of $C$ and $x\in P(X)$. A morphism $(X,x)\to (Y,y)$ is a morphism $f\colon X\to Y$ in $C$ such that the induced map $P(Y)\to P(X)$ sends $y$ to $x$. 

The projection
\[
\mc P\to C,\qquad (X,x)\mapsto X
\] 
endows $\mathcal P$ with the structure of a category fibered in groupoids. We say that $\mathcal P$ is the category fibered in groupoids associated with $P$.

Let $P_1$ and $P_2$ be presheaves on $C$, and let $\mathcal P_1$ and $\mathcal P_2$ denote their associated categories fibered in groupoids. A natural transformation $f\colon P_1\to P_2$ defines a functor 
\[
F\colon \mc P_1\to\mc P_2,\qquad(X,x)\mapsto (X,f_X(x)). 
\]
It is straightforward to check that the assignment $f\mapsto F$ defines an isomorphism of categories 
\[
\Hom_{\PSh(C)}(P_1,P_2)\xrightarrow{\cong} \HOM_{/C}(\mc P_1,\mc P_2). 
\]
Moreover, this isomorphism is compatible with composition. Therefore, we obtain a fully faithful functor $\PSh(C)\longrightarrow \CFG_{/C}$. 

Since this functor is fully faithful, we shall often identify a presheaf with its associated category fibered in groupoids. By abuse of notation, we write $P$ for the category fibered in groupoids associated with a presheaf $P$.

\subsubsection{Stacks}
We now assume that $C$ is endowed with a Grothendieck topology, so that $C$ becomes a site. 
A \emph{stack} on $C$ is a category fibered in groupoids over $C$ satisfying a suitable descent condition \cite[Definition~4.6.1]{Ols16}. 

We next recall several notions and results about stacks. Let $P$ be a presheaf on $C$, viewed as a category fibered in groupoids over $C$. Then $P$ is a sheaf if and only if it is a stack. 

Assume that the site $C$ is subcanonical, that is, for every object $X$ of $C$, the representable presheaf $h_X \coloneqq \Hom_C(-,X)$ is a sheaf. In this case,  $h_X$ defines a stack on $C$. By abuse of notation, we shall also denote this stack by $X$.

Assume that $C$ is subcanonical, and let $\mathcal X$ be a stack on $C$. We say that $\mathcal X$ is \emph{representable} if there exists an object $X$ of $C$ such that $\mathcal X \cong X$. In this case, we also say that $\mathcal X$ is represented by $X$.

For a site $C$, we denote by $C^\sim$ its associated topos. 

\subsection{Stacks on schemes}
Let $S$ be a scheme. Let $\Sch_{/S}$ denote the category of $S$-schemes, endowed with the \'etale topology.  This site is called the big \'etale site of $S$. It is subcanonical.

\begin{defn}
Let $f\colon \mc X\to \mc Y$ be a morphism of stacks on $\Sch_{/S}$. 
\begin{enumerate}
    \item We say that $f$ is \emph{representable by schemes} if, for every $S$-scheme $U$ and every morphism $U\to \mc Y$, the fiber product $\mc X\times_{\mc Y}U$ is represented by an $S$-scheme. 
    \item Assume that $f$ is representable by schemes. Let $P$ be a property of morphisms of schemes that is local on the target for the étale topology. We say that $f$ has property $P$ if, for every $S$-scheme $U$ and every morphism $U\to \mc Y$, the induced morphism of schemes 
    \[
    \mc X\times_{\mc Y}U\to U
    \]
    has property $P$. 
\end{enumerate}
\end{defn}

We now recall the definitions of algebraic spaces, algebraic stacks, and Deligne--Mumford stacks. 
\begin{defn}\label{defn: algebraic stacks}
We make the following definitions.
\begin{enumerate}
    \item An \emph{algebraic space} over $S$ is a sheaf of sets $X$ on $\Sch_{/S}$ satisfying the following conditions: 
    \begin{enumerate}
    \item The diagonal morphism $X\to X\times_SX$ is representable by schemes. This condition is equivalent to requiring that, for every morphism $T\to X$ from an $S$-scheme $T$ is representable by schemes. 
    
    \item There exists an \'etale  surjective morphism $U\to X$ from an $S$-scheme $U$. 
\end{enumerate}
    \item An \emph{algebraic stack} over $S$ is a stack $\mc X$ on $\Sch_{/S}$ satisfying the following conditions: 
\begin{enumerate}
    \item The diagonal morphism $\mc X\to \mc X\times_S\mc X$ is representable by algebraic spaces; that is, for every algebraic space $U$ and every morphism $ U\to \mc X\times_S\mc X$, the fiber product $\mc X\times_{\mc X\times_S\mc X}U$ is a sheaf and represented by an algebraic space. 
    
    \item There exists a smooth surjective morphism $U\to \mc X$ from an $S$-scheme $U$. 
\end{enumerate}
\item A \emph{Deligne--Mumford stack} over $S$ is an algebraic stack $\mc X$ for which there exists an \'etale surjective morphism $U\to \mc X$ from an $S$-scheme $U$. 
\end{enumerate}
\end{defn}

An $S$-scheme, viewed as a stack on $\Sch_{/S}$, is a \DM stack. 

\subsubsection{Basic properties}
Many familiar notions for schemes extend to algebraic stacks.
We recall some of them for later use. 

Let $P$ be a property of $S$-schemes that is local for the smooth
topology. More precisely, we assume that for every smooth morphism
$U\to X$ of $S$-schemes, $U$ has property $P$ whenever $X$ does,
and that the converse holds if $U\to X$ is surjective.

We say that an algebraic stack $\mc X$ over $S$ has property $P$
if there exists a smooth surjective morphism $U\to \mc X$
from an $S$-scheme $U$ with property $P$.
In this case, every $S$-scheme $V$ admitting a smooth morphism
$V\to \mc X$ also has property $P$.
Indeed, choose an \'etale surjective morphism
$W\to U\times_{\mc X}V$ from a scheme $W$.
Since $W\to U$ is smooth and $W\to V$ is smooth and surjective,
$W$ and hence $V$ have property $P$.

For example, we may take $P$ to be the property of being smooth
over $S$ or of being locally of finite type over $S$.

We say that an algebraic stack $\mc X$ over $S$ is \emph{quasi-compact} if there exists a smooth surjective morphism $U\to \mc X$ from a quasi-compact $S$-scheme $U$.
We denote by $|\mc X|$ the underlying topological space of $\mc X$ as defined in \cite[\Tag{04Y8}]{StacksProject}. By \cite[\Tag{04YC}]{StacksProject}, $\mc X$ is quasi-compact if and only if $|\mc X|$ is quasi-compact. We say that $\mc X$ is of finite type over $S$ if it is quasi-compact and locally of finite type over $S$. 

Let $f\colon \mc X\to\mc Y$ be a morphism of algebraic stacks over $S$.
We say that $f$ is \emph{quasi-compact} if, for every morphism
$U\to\mc Y$ from a quasi-compact $S$-scheme $U$, the fiber product
$\mc X\times_{\mc Y}U$ is quasi-compact.
We say that $f$ is \emph{quasi-separated} if its diagonal
$\Delta_f\colon \mc X\to\mc X\times_{\mc Y}\mc X$ is quasi-compact
and quasi-separated \cite[\Tag{04YW}]{StacksProject}. We also require that the diagonal of $\Delta_f$ is also quasi-compact. For morphisms of schemes, the diagonal is a monomorphism
and hence is automatically quasi-separated. For morphisms of algebraic stacks, however, the diagonal need not be a monomorphism.

\subsubsection{Valuative criteria}
Let $f\colon \mc X\to \mc Y$ be a morphism of algebraic stacks over $S$.
We refer to \cite[\Tag{04YW} and~\Tag{0CL5}]{StacksProject} for the
definitions of separatedness and properness of $f$, respectively. We recall the valuative criteria for these properties in the setting of algebraic stacks.

Let $R$ be a valuation ring with fraction field $K$.
Consider the solid arrows in the diagram
\begin{equation}\label{eq:valuative-criterion}
    \vcenter{\xymatrix@C=4em@R=3em{
        \operatorname{Spec} K \ar[r]^-x \ar[d]_j
            & \mc X \ar[d]^f \\
        \operatorname{Spec} R \ar[r]_-y \ar@{..>}[ur]^-a
            & \mc Y
    }}
\end{equation}
together with a $2$-isomorphism
$\gamma\colon y\circ j\xrightarrow{\sim} f\circ x$,
where $j$ is the canonical morphism.
A \emph{lift} is a triple $(a,\alpha,\beta)$ consisting of a morphism
$a\colon \operatorname{Spec} R\to\mc X$ and $2$-isomorphisms
\[
    \alpha\colon a\circ j\xrightarrow{\sim}x,
    \qquad
    \beta\colon y\xrightarrow{\sim}f\circ a
\]
such that $f(\alpha)\circ\beta|_K=\gamma$.
An isomorphism between two lifts $(a,\alpha,\beta)$ and
$(a',\alpha',\beta')$ is a $2$-isomorphism
$\theta\colon a\xrightarrow{\sim}a'$ such that
\[
    \alpha'\circ\theta|_K=\alpha,
    \qquad
    f(\theta)\circ\beta=\beta'.
\]

\begin{lem}\label{lem:valuative-criteria}
    Assume that $f$ is quasi-separated.
    \begin{enumerate}
        \item The morphism $f$ is separated if and only if, for every
        diagram \eqref{eq:valuative-criterion} and every $\gamma$ as above,
        any two lifts are uniquely isomorphic.

        \item Assume in addition that $f$ is of finite type.
        Then $f$ is proper if and only if it is separated and the
        following condition holds.
        For every diagram \eqref{eq:valuative-criterion} and every
        $\gamma$ as above, there exist a field extension $K'/K$ and
        a valuation ring $R'$ of $K'$ dominating $R$ such that
        the outer rectangle of the diagram
        \[
            \xymatrix@C=3em@R=2.5em{
                \operatorname{Spec} K' \ar[r] \ar[d]_{j'}
                    & \operatorname{Spec} K \ar[r]^-x \ar[d]_(.23)j
                    & \mc X \ar[d]^f \\
                \operatorname{Spec} R' \ar[r] \ar@{..>}[urr]
                    & \operatorname{Spec} R \ar[r]_-y
                    & \mc Y
            }
        \]
        admits a lift with respect to the $2$-isomorphism
        induced by $\gamma$. 
        \item If $f\colon \mc X\to \mc Y$ is a proper morphism of Deligne--Mumford stacks, one can take a field extension $K'/K$ in (2) to be a finite separable extension.
    \end{enumerate}
\end{lem}
\begin{proof}
    In the terminology of \cite[\Tag{0CLA}, \Tag{0CLG}, and~\Tag{0CLK}]{StacksProject},
    (1) follows from \cite[\Tag{0CLT} and~\Tag{0CLU}]{StacksProject},
    and (2) follows from (1) and \cite[\Tag{0CLZ}]{StacksProject}. (3) follows from \cite[Th\'eor\`eme 7.3]{LaumonMoretBailly2000}. 
\end{proof}

We recall the following result. 
\begin{lemma}\label{lemma: separated DM}
Let $\mc X$ be a separated \DM stack over $S$. Then the diagonal $\mc X\to \mc X\times_S\mc X$ is finite and unramified. In particular, the diagonal is representable by schemes. 
\end{lemma}
\begin{proof}
Since $\mc X$ is a \DM stack, its diagonal is formally unramified
by \cite[Theorem~8.3.3]{Ols16}. It is also proper, hence of finite type, since $\mc X$ is separated. Thus the diagonal is unramified and in particular locally quasi-finite. The finiteness now follows from \cite[\Tag{0A4X}]{StacksProject}. 
\end{proof}

\section{De Rham and Crystalline Cohomology of \DM Stacks}\label{sec: crys}
In this section, we generalize the constructions of de Rham and crystalline cohomology to \DM stacks. 
\subsection{\'Etale sites and de Rham cohomology}\label{subsection: Etale sites and de Rham cohomology}
We first recall the definition of the small \'etale site of a \DM stack. 
\begin{defn}
Let $S$ be a scheme, and $\mc X$ be a \DM stack over $S$. We define the category $\mc X_{\et}$ as follows. An object of $\mc X_{\et}$ is an \'etale morphism $U\to \mc X$, where $U$ is an $S$-scheme. Given two objects 
    $f\colon U\to \mc X$ and $g\colon V\to \mc X$, a morphism $f\to g$ is a pair $(h,\sigma)$ consisting of  an $S$-morphism $h\colon U\to V$ and  an isomorphism $\sigma\colon f\overset{\cong}{\to}g\circ h$ in the category $\HOM_{/\Sch_{S}}(U,\mc X)$. 
When no confusion can arise, we simply write $U$ for the object $U\to \mc X$ of $\mc X_{\et}$ and 
$h$ for the morphism $(h,\sigma)$. Note that $h$ is automatically \'etale.

Let $U$ be an object of $\mc X_\et$. An \emph{\'etale covering} of $U$ is a family of morphisms $\{h_i\colon U_i\to U\}_{i\in I}$ in $\mc X_{\et}$ such that $U=\bigcup_{i\in I}h_i(U_i)$. These coverings define  a Grothendieck topology on $\mc X_\et$. The resulting site is called the \emph{small \'etale site} of $\mc X$. This site is subcanonical. 
A sheaf on the site $\mc X_{\et}$ is called an \emph{\'etale sheaf} on $\mc X$. 
\end{defn}

Let $S$ be a scheme and $\mc X$ be a \DM stack over $S$. We define the sheaf of K\"ahler differentials on $\mc X$ as an \'etale sheaf. 
\begin{defn}
We define $\Omega^1_{\mc X/S}$ to be the presheaf of abelian groups on $\mc X_{\et}$ given by
\[
\Omega^1_{\mc X/S}(U)
\coloneqq
\Gamma(U,\Omega^1_{U/S})
\]
for every object $U\to\mc X$ of $\mc X_{\et}$. 
\end{defn}
\begin{lem}
The presheaf $\Omega^1_{\mc X/S}$ is an \'etale sheaf. 
\end{lem}
\begin{proof}
    Let $\{U_i\to U\}_{i\in I}$ be a covering in $\mc X_\et$. We show that the sequence 
    \[
    0\to \Gamma(U,\Omega_{U/S}^1)\to \prod_{i\in I}\Gamma(U_i,\Omega_{U_i/S}^1)\to\prod_{i,j\in I}\Gamma(U_i\times_UU_j,\Omega_{U_i\times_UU_j/S}^1)
    \]
    is exact. Since each morphism $U_i\to U$ is \'etale, we have
\[
\Omega^1_{U_i/S}\cong \Omega^1_{U/S}\otimes_{\cO_U}\cO_{U_i}.
\]
    Then the exactness follows from the fact that quasi-coherent sheaves are sheaves for the \'etale topology. 
\end{proof}

For each integer $i\geq0$, set $\Omega_{\mc X/S}^i\coloneqq \wedge^i\Omega_{\mc X/S}^1$. 
For every object $U$ of $\mc X_\et$, the de Rham complex on $U$ 
\[
\cO_{U}\to \Omega_{U/S}^1\to \Omega_{U/S}^2\to\cdots
\]
induces a complex of abelian groups 
\[
\cO_{\mc X}(U)\to \Omega_{\mc X/S}^1(U)\to \Omega_{\mc X/S}^2(U)\to\cdots . 
\]
Since these maps are functorial in $U$, they define a complex of \'etale sheaves on $\mc X_{\et}$:
\[
\Omega_{\mc X/S}^\bullet\colon \cO_{\mc X}\to \Omega_{\mc X/S}^1\to \Omega_{\mc X/S}^2\to\cdots. 
\]
This complex is called the \emph{de Rham complex} of $\mc X$ over $S$. 

\begin{defn}
Assume that $S=\Spec(A)$ is an affine scheme. 
We define the \emph{de Rham cohomology complex} of $\mc X$ over $A$ by 
\[
\sR\Gamma_{\dR}(\mc X/A)\coloneqq \sR\Gamma(\mc X_\et,\Omega_{\mc X/S}^\bullet). 
\]
This is an object of the derived category $\sD(A)$. 
Its cohomology groups are called the \emph{de Rham cohomology groups} of $\mc X$ over $A$ and are denoted by $\H_\dR^i(\mc X/A)$. 
\end{defn}

\begin{lem}\label{lem finiteness of de Rham cohomology}
Assume that $S=\Spec(A)$ is an affine Noetherian scheme 
and that $\mc X$ is proper over $S$. Then the cohomology groups 
\[
\H^j_\dR(\mc X/A),\qquad \H^j(\mc X_\et,\Omega_{\mc X/S}^i)
\]
are finitely generated $A$-modules. 
\end{lem}
\begin{proof}
By \cite[Theorem~1]{Fal03} or \cite[Theorem~10.13]{Ols07}, the $A$-modules
    $\H^j(\mc X_\et,\Omega_{\mc X/S}^i)$ are finitely generated for all $i,j\geq0$. 
     The finiteness of $\H^i_{\rm dR}(\mc X/S)$ follows from the Hodge-to-de Rham spectral sequence 
    \[
    E_1^{ij}=\H^j(\mc X_\et,\Omega_{\mc X/S}^i)\Rightarrow\H^{i+j}_{\rm dR}(\mc X/A). 
    \]
\end{proof}
\begin{rem}\label{rem: cohomology is not bounded}
    The complexes $\sR\Gamma_{\dR}(\mc X/A)$ and $\sR\Gamma(\mc X_\et,\Omega_{\mc X/S}^i)$ need not be bounded above, even when $A$ is a field. 
Consequently, these complexes are not necessarily perfect, which can cause technical difficulties in proving various properties. See, for example, \Cref{cor: finiteness of crystalline cohomology}.

   To illustrate this phenomenon, let $k$ be a field of characteristic $p$, and let $\mc X=[\Spec(k)/\F_p]$, where $\F_p$ is regarded as a constant group scheme acting trivially on $\Spec(k)$. Then $\sR\Gamma(\mc X_\et,\mc O_{\mc X})$ is canonically isomorphic to the group cohomology complex $\sR\Gamma(\F_p,k)$, which is not bounded above. 
\end{rem}

\subsection{Crystalline sites}
In this subsection, 
we introduce the crystalline site of a Deligne--Mumford stack and study some of its basic properties. 
For the definition of the crystalline site, we largely follow  \cite{Ols07b}. However, our setting differs slightly from that of loc.\ cit., since we work in an adic situation, i.e., in the notation below, we take the $I$-adic topology on $A$ into account and require that the PD-thickening $T$ in the definition below to live on $\Spf(A)$.


Let $A$ be a commutative ring equipped with a PD ideal $(I,\gamma)$. We assume that $A$ is Noetherian, $I$-adically complete and separated, and that $I$ contains a power of a prime number. 
For each integer $n\geq0$, we set $A_n\coloneqq A/I^{n+1}$. We denote by $\gamma_n$ the PD structure on $I/I^{n+1}$ induced by $\gamma$.

Let $\mc X$ be a \DM stack over $A_0$. 
We begin by defining the underlying category of the \'etale crystalline site of $\mc X$ over $A$. 
\begin{defn}
    Let $\mc X$ be a \DM stack over $A_0$. The category $(\mc X/A)_\crys$ is defined as follows. 
    An object of $(\mc X/A)_\crys$ consists of a triple $(U,T,\delta)$  where 
\begin{itemize} 
\item $U\to\mc X$ is an object of $\mc X_\et$,

\item $T$ is an $A$-scheme such that $I^{n+1}\cO_T=0$ for some $n\ge0$,

\item $U\hookrightarrow T$ is a closed immersion over $\Spec(A)$,

\item $\delta$ is a PD structure on the ideal sheaf defining
$U\hookrightarrow T$, compatible with $\gamma$.
\end{itemize}

    Given two objects $(U,T,\delta)$ and $(U',T',\delta')$, 
    a morphism 
    \[(U,T,\delta)\to (U',T',\delta')\]
    consists of a triple $(f_U,f_T,\sigma)$ where 
    \begin{itemize}
        \item $f_U\colon U\to U'$ is a morphism of $A$-schemes, 
        \item $f_T\colon T\to T'$ is a  morphism of $A$-schemes compatible with the PD structures $\delta$ and $\delta'$, 
        \item $\sigma$ is a $2$-isomorphism between the structure morphism $U\to\mc X$ and the composite
\[
U\xrightarrow{f_U}U'\to\mc X, 
\]
    \end{itemize}
 such that the diagram 
\[
\xymatrix{
U\ar[r]^{f_U}\ar[d] &
U'\ar[d]\\
T\ar[r]^{f_T} &
T'
}
\]
commutes. 
\end{defn}

\begin{remark}\label{remark: crystalline site}
We record several remarks concerning the above definitions. 
\begin{enumerate}
    \item Let $(U,T,\delta)$ be an object of $(\mc X/A)_\crys$. 
    By assumption, some power of a prime number vanishes on $T$. As observed in \cite[Example~3.2(4)]{BO78}, it follows that
the closed immersion $U\hookrightarrow T$ is a nil-immersion;
that is, every local section of the ideal sheaf defining
$U\hookrightarrow T$ is nilpotent.
In particular, $U\hookrightarrow T$ induces a homeomorphism
on the underlying topological spaces. 
 
\item 
For each integer $n\geq0$, the category $(\mc X/A_n)_\crys$ is defined with respect to the PD ring 
 $(A_n,(I/I^{n+1},\gamma_n))$ in place of $(A,(I,\gamma))$. 
 This category is naturally identified with the full subcategory of $(\mc X/A)_\crys$ consisting of objects $(U,T,\delta)$ such that the  structure morphism $T\to \Spec(A)$ factors through the closed subscheme $\Spec(A_n)$. 

Under this identification, 
an object $(U,T,\delta)$ of $(\mc X/A)_\crys$ belongs to $(\mc X/A_n)_\crys$ if and only if it admits a morphism to an object of $(\mc X/A_n)_\crys$. Consequently, the inclusion functor 
\[
(\mc X/A_n)_\crys\to (\mc X/A)_\crys
\]
preserves all nonempty limits that exist in $(\mc X/A_n)_\crys$. 
\end{enumerate}
\end{remark}

As in the case of schemes, the category $(\mc X/A)_{\crys}$ admits finite nonempty products and fiber products. This is proved in \cite{Ols07b}. For later reference, we recall the precise statement.

\begin{lemma}[{\cite[Corollaries~1.4.7 and~1.4.9]{Ols07b}}]\label{lemma: crystalline site admits products and fiber products}
The following statements hold. 
\begin{enumerate}
    \item The category $(\mc X/A)_\crys$ admits products of any two objects. Let $(U,T,\delta)$ be the product of $(U_1,T_1,\delta_1)$ and $(U_2,T_2,\delta_2)$. Then the projection morphisms induce an isomorphism 
    \[
    U\overset{\cong}{\to}U_1\times_{\mc X}U_2. 
    \]
 
\item The category $(\mc X/A)_{\crys}$ admits fiber products. 
Let 
    \[
f_1\colon (U_1,T_1,\delta_1)\to (U,T,\delta),
\qquad
f_2\colon (U_2,T_2,\delta_2)\to (U,T,\delta)
\]
be two morphisms in $(\mc X/A)_{\crys}$, and let $(U',T',\delta')$ denote their fiber product.  
Then the canonical morphism 
\[
U'\overset{\cong}{\to}  U_1\times_UU_2\]
is an isomorphism. 
If $T_1\to T$ is \'etale, then the canonical morphism 
\[T'\overset{\cong}{\to} T_1\times_TT_2\]
is an isomorphism. 
\end{enumerate}
\end{lemma}
\begin{proof}
    By \Cref{remark: crystalline site}(2), it suffices to prove the assertions for $(\mc X/A_n)_\crys$ for every $n\geq0$. The existence statements are proved in \cite[Corollaries~1.4.7 and~1.4.9]{Ols07b}, and the remaining assertions follow from the proofs given there. 
\end{proof}

\begin{defn}
    Let $\mc X$ be a \DM stack over $A_0$. A family
\[
\{(U_i,T_i,\delta_i)\to (U,T,\delta)\}_{i\in J}
\]
of morphisms in $(\mc X/A)_\crys$ is called an \emph{\'etale covering} if $\{T_i\to T\}_{i\in J}$ is an \'etale covering. 

Using \Cref{lemma: crystalline site admits products and fiber products}(2), one checks that these coverings form a pretopology on $(\mc X/A)_{\crys}$. The resulting site is called the \emph{\'etale crystalline site} of $\mc X$ over $A$, and the associated topos is called the \emph{crystalline topos} of $\mc X$ over $A$. It is straightforward to verify that this site is subcanonical. 
\end{defn}

As in the case of schemes, computations on the crystalline site  can often be reduced to computations on the small \'etale site via the following morphism of topoi. 

\begin{const}\label{const morphism of topoi from crys to et}
    We define a morphism of topoi 
    \[
        u=u_{\mc X/A}\colon (\mc X/A)_\crys^\sim\to \mc X_\et^\sim
    \]
    as follows. For a sheaf $\mc F$ on $\mc X_\et$, define a sheaf $u^{-1}\mc F$ on $(\mc X/A)_\crys$ by 
    \[
    u^{-1}\mc F\colon (\mc X/A)_\crys^{\rm op}\to {\rm Sets},\qquad (U,T,\delta)\longmapsto \mc F(U).     \]

    For a sheaf $\mc G$ on $(\mc X/A)_\crys$, define a sheaf $u_\ast\mc G$ on $\mc X_\et$ by 
    \[
    u_\ast\mc G\colon \mc X_\et^{\rm op}\to {\rm Sets},\qquad U\longmapsto \Gamma((U/A)_\crys,\mc G). 
    \]
These constructions define an adjoint pair $u^{-1}\dashv u_\ast$. Moreover, $u^{-1}$ preserves finite limits. Hence $(u^{-1},u_\ast)$  defines a morphism of topoi $(\mc X/A)_\crys^\sim\to \mc X_\et^\sim$. 

We also define 
\[
f_{\mc X/A}\colon (\mc X/A)_\crys^\sim\to \Spec(A)_\et^\sim
\]
to be the composite 
\[
(\mc X/A)_\crys^\sim\xrightarrow{u_{\mc X/A}}\mc X_\et^\sim \to \Spec(A)_\et^\sim. 
\]
\end{const}

\begin{lem}\label{lem: etale localization of crystalline topos}
Let $U\to \mc X$ be an object of $\mc X_\et$, and let $h_U$ denote the sheaf on $\mc X_\et$ represented by $U$. 
Then the localized topos $\bigl((\mc X/A)_\crys^\sim\bigr)_{/u^{-1}h_U}$ is canonically equivalent to $(U/A)_\crys^\sim$. 
\end{lem}
\begin{proof}
Let $C$ be the category whose objects are tuples $(V,T,\delta,\varphi)$ where 
 $(V,T,\delta)$ is an object of $(\mc X/A)_\crys$ and $\varphi\in u^{-1}h_U\bigl((V,T,\delta)\bigr)$. We endow $C$ with the Grothendieck topology defined by declaring a family 
 \[
 \{(V_i,T_i,\delta_i,\varphi_i)\to (V,T,\delta,\varphi)\}_{i\in J}
 \]
 to be a covering if $\{(V_i,T_i,\delta_i)\to (V,T,\delta)\}_{i\in J}$ is a covering  in $(\mc X/A)_\crys$. It is a standard fact in topos theory that 
 the topos associated with $C$ is 
the localized topos $\bigl((\mc X/A)_\crys^\sim\bigr)_{/u^{-1}h_U}$. 

On the other hand, we have 
\[u^{-1}h_U\bigl((V,T,\delta)\bigr)={\rm Hom}_{\mc X_\et}(V,U). 
\]
Hence, the site $C$ is canonically equivalent to $(U/A)_\crys$. The assertion follows.   
\end{proof}

\subsubsection{Points of the crystalline topos}

Let $(U,T,\delta)$ be an object of $(\mc X/A)_\crys$, and let $T'$ be an object of $T_\et$. Since an \'etale morphism is flat, the PD structure $\delta$ extends uniquely to a PD structure $\delta'$ on the ideal sheaf defining the closed immersion 
\[
U'\coloneqq T'\times_TU\hookrightarrow T'. 
\]
The assignment $T'\mapsto (U',T',\delta')$ defines a functor 
\[
\rho\colon T_\et\to (\mc X/A)_\crys. 
\]
This functor sends covering families to covering families. Thus we obtain a functor 
\[
i_{(U,T,\delta)}^{-1}\colon (\mc X/A)_\crys^\sim\to T_\et^\sim,\qquad\mc G\mapsto \mc G\circ\rho. 
\]
This functor preserves all limits and colimits. In particular, it is left exact and
admits a right adjoint. Hence it defines a morphism of topoi 
\[
i_{(U,T,\delta)}\colon T_\et^\sim\to (\mc X/A)_\crys^\sim. 
\]

We use the morphism $i_{(U,T,\delta)}$ to construct points of the topos $(\mc X/A)_\crys^\sim$. Let $\bar{x}\to T$ be a geometric point. This induces a morphism of topoi 
\[
{\rm Sets}\cong \bar{x}_\et^\sim\to T_\et^\sim. 
\]
Composing this morphism with $i_{(U,T,\delta)}$, we obtain a morphism 
\[
{\rm Sets}\to (\mc X/A)_\crys^\sim. 
\]
We denote the corresponding stalk functor by $\mc G\mapsto \mc G_{\bar{x}}$. 


As in the case of crystalline sites of schemes, the topos $(\mc X/A)_\crys^\sim$ has enough points. More precisely, the points obtained as above form a conservative family of points of the topos $(\mc X/A)_\crys^\sim$. Equivalently, a morphism $\mc F\to \mc G$ of sheaves on $(\mc X/A)_\crys$ is an isomorphism if and only if, for every object $(U,T,\delta)$ of $(\mc X/A)_\crys$ and every geometric point $\bar{x}\to T$, the induced map $\mc F_{\bar{x}}\to \mc G_{\bar{x}}$ is bijective. 

\subsubsection{PD envelopes}\label{sssec: PD envelopes}
We recall Olsson's extension of the theory of PD envelopes to algebraic stacks, restricting ourselves to the case of \DM stacks. To this end, we introduce the following $2$-categories $\mc C$ and $\mc C'$. 

The $2$-category $\mc C$ is defined as follows. An object of $\mc C$ is a closed immersion $\mc Z\hookrightarrow \mc W$ of \DM stacks over $\Spec(A)$ such that $\gamma$ extends to $\mc Z$. For two objects $\mc Z\overset{f}{\to} \mc W$ and $\mc Z'\overset{f'}{\to} \mc W'$, the category 
\[
\HOM_{\mc C}(\mc Z\to \mc W, \mc Z'\to \mc W')
\]
is the category whose objects are 
triples $(g,h,\alpha)$ where $g$ and $h$ are $A$-morphisms 
\[
g\colon \mc Z\to \mc Z',\qquad h\colon \mc W\to \mc W'
\]
and $\alpha$ is an isomorphism 
\[
\alpha\colon f'g \overset{\cong}{\to}hf. 
\]
A morphism $(g,h,\alpha)\to (g',h',\alpha')$ is a pair of isomorphisms 
\[
\beta\colon g\overset{\cong}{\to} g',\qquad\gamma\colon h\overset{\cong}{\to}h'
\]
such that the diagram 
\[
\xymatrix{
f'g\ar[r]^-{\alpha}\ar[d]_-{{\rm id}_{f'}\cdot\beta}&hf\ar[d]^-{\gamma \cdot{\rm id}_f}\\
f'g'\ar[r]^-{\alpha'}&h'f
}
\]
commutes. 

The $2$-category $\mc C'$ is defined as follows. An object of $\mc C'$ is a closed immersion $i\colon\mc Z\to \mc W$ of \DM stacks over $\Spec(A)$ together with a PD structure on the ideal sheaf defining $i$, compatible with $\gamma$. Given two objects $\mc Z\hookrightarrow \mc W$ and $\mc Z'\hookrightarrow \mc W'$, the category 
\[
\HOM_{\mc C'}(\mc Z\hookrightarrow \mc W, \mc Z'\hookrightarrow \mc W')
\]
is the full subcategory of $\HOM_{\mc C}(\mc Z\hookrightarrow \mc W, \mc Z'\hookrightarrow \mc W')$ consisting of those triples $(g,h,\alpha)$ for which $h\colon\mc W\to\mc W'$ is a PD morphism. 

There is a natural functor $
F\colon \mc C'\to \mc C$ 
obtained by forgetting the PD structures.

\begin{thm}[{\cite[Theorem~1.2.3]{Ols07b}}]\label{thm: theorem of Olsson}

Let $\mc Z\hookrightarrow \mc W$ be an object of $\mc C$. Then there exists an object $\mc Z\hookrightarrow D_{\mc Z,\gamma}(\mc W)$ of $\mc C'$ together with a morphism 
\begin{equation}\label{equation: PD envelope}
    F(\mc Z\hookrightarrow D_{\mc Z,\gamma}(\mc W))\to (\mc Z\hookrightarrow \mc W)
\end{equation}
in $\mc C$ such that, for every object $\mc Z'\hookrightarrow \mc W'$ of $\mc C'$, composition with \eqref{equation: PD envelope} induces an equivalence 
\[
\HOM_{\mc C'}\bigl(\mc Z'\hookrightarrow \mc W', \mc Z\hookrightarrow D_{\mc Z,\gamma}(\mc W)\bigr)
\overset{\cong}{\to} \HOM_{\mc C}\bigl(F(\mc Z'\hookrightarrow \mc W'), \mc Z\hookrightarrow \mc W\bigr). 
\]
Moreover, the morphism $\mc Z\to \mc Z$ in \eqref{equation: PD envelope} is the identity. Finally, for every flat morphism $\mc W_1\to \mc W$, the natural morphism 
\[
D_{\mc Z\times_{\mc W}\mc W_1,\gamma}(\mc W_1)\to D_{\mc Z,\gamma}(\mc W)\times_{\mc W}\mc W_1
\]
is an isomorphism.  
\end{thm}

\begin{remark}
We record two consequences of the construction. 
\begin{enumerate}
    \item By the construction of $D_{\mc Z,\gamma}(\mc W)$ in \cite[1.2.4--1.2.9]{Ols07b}, the morphism  $D_{\mc Z,\gamma}(\mc W)\to \mc W$ is representable and affine. 

    \item Let $U\to \mc W$ be an \'etale morphism from an $A$-scheme $U$. Then the base change 
    \[
    D_{\mc Z,\gamma}(\mc W)\times_{\mc W}U
    \]
is canonically isomorphic to the classical PD envelope of the closed immersion $\mc Z\times_{\mc W}U\hookrightarrow U$ of schemes. 

Indeed, by~(1), the base change $D_{\mc Z,\gamma}(\mc W)\times_{\mc W}U$ is an affine $U$-scheme. Moreover, by compatibility with flat base change, we have 
\[
D_{\mc Z\times_{\mc W}U,\gamma}(U)\cong D_{\mc Z,\gamma}(\mc W)\times_{\mc W}U. 
\]
Restricting the universal property of
$D_{\mc Z\times_{\mc W}U,\gamma}(U)$
to objects $\mc Z'\hookrightarrow\mc W'$ of $\mc C'$ for which $\mc W'$ is a scheme, we see that
$D_{\mc Z\times_{\mc W}U,\gamma}(U)$
satisfies the universal property of the classical PD envelope. 
\end{enumerate}
\end{remark}

\begin{lem}\label{lem: basic property of PD envelope}
Let $\mc Z\hookrightarrow \mc W$ be an object of $\mc C$. Assume that the structure morphism $\mc Z\to \Spec(A)$ factors through $\Spec(A_0)$. Then, for every integer $n\geq0$, the canonical morphism 
\[
\mc D_{\mc Z,\gamma_n}\bigl(\mc W\times_{\Spec(A)}\Spec(A_n)\bigr)\to \mc D_{\mc Z,\gamma}(\mc W)\times_{\Spec(A)}\Spec(A_n)
\]
is an isomorphism. 
\end{lem}
\begin{proof}
Since the assertion is \'etale local on $\mc W$, we may assume that $\mc W$, and hence $\mc Z$, is a scheme.  Since $I^{n+1}\subset I$ is a sub PD ideal, the assertion then follows from \cite[3.20, Remarks~8)]{BO78}. 
\end{proof}

\subsubsection{Functoriality}\label{sssec: Functoriality of crystalline topoi}
We now describe the functoriality of crystalline topoi. 

    Let $A'$ be a Noetherian $A$-algebra. Assume that $A'$ is equipped with a PD ideal $(I',\gamma')$ such that the structure morphism $A\to A'$ is a PD morphism, i.e.,  it maps $I$ into $I'$ and is compatible with the given PD structures. We further assume that $A'$ is $I'$-adically complete and separated. Let $g\colon \Spec(A')\to\Spec(A)$ denote the induced morphism. For each integer $n\geq0$, set $A'_n\coloneqq A'/I'^{n+1}$.

Consider a commutative diagram 
\[
\xymatrix{
\mc X'\ar[r]^-g\ar[d]&\mc X\ar[d]\\
\Spec(A')\ar[r]^-g&\Spec(A),
}
\]
where $\mc X$ is a \DM stack over $A_0$ and $\mc X'$ is a \DM stack over $A'_0$.  In this subsection, 
we recall the construction of the induced morphism of topoi 
\[
g_{\crys}\colon (\mc X'/A')_\crys^\sim\to 
(\mc X/A)_\crys^\sim. 
\]

\begin{const}
Let $(U,T,\delta)$ be an object of $(\mc X/A)_{\crys}$ and $(U',T',\delta')$ be an object of $(\mc X'/A')_{\crys}$. Define 
\[
\operatorname{PDHom}_g\bigl((U',T',\delta'),(U,T,\delta)\bigr)
\]
to be the set of pairs $(h,\sigma)$ satisfying the following conditions: 
\begin{itemize}
    \item  $h$ is a PD morphism  $T'\to T$ for which the diagram 
\[
\xymatrix{T'\ar[d]^-{h}\ar[r]&\Spec(A')\ar[d]^-g\\
T\ar[r]&\Spec(A)
}
\]
commutes. Note that $h$ restricts to a morphism $h_U\colon U'\to U$. 

\item $\sigma$ is an isomorphism between the two composites 
\[
U'\to \mc X'\overset{g}{\to}\mc X\qquad\text{and}\qquad
U'\overset{h_U}{\to} U\to\mc X. 
\]
\end{itemize}
When no confusion arises, we simply write $h$ for $(h,\sigma)$. An element of $\operatorname{PDHom}_g\bigl((U',T',\delta'),(U,T,\delta)\bigr)$ 
is called a \emph{$g$-PD morphism} $(U',T',\delta')\to (U,T,\delta)$. 
\end{const}

\medskip

Fix an object $(U,T,\delta)$ of $(\mc X/A)_\crys$. The assignment $(U',T',\delta')\mapsto \operatorname{PDHom}_g\bigl((U',T',\delta'),(U,T,\delta)\bigr)$ defines a presheaf on $ (\mc X'/A')_\crys$, which we denote by $g^{-1}_\crys(U,T,\delta)$. 
By \cite[Proposition~5.7]{BO78}, the functor $g^{-1}_\crys$ extends to a functor 
\[
\phi\colon \PSh((\mc X/A)_\crys)\to \PSh((\mc X'/A')_\crys). 
\]
Moreover, this extension admits a right adjoint, which we denote by $g_{\crys\ast}$. 
\begin{lem}[{cf.~\cite[Proposition~5.8]{BO78}}]\label{lem: g defines a morphism of crystalline topos}
The following statements hold: 
\begin{enumerate}
\item For every object $(U,T,\delta)$ of $(\mc X/A)_\crys$, the presheaf $g_\crys^{-1}(U,T,\delta)$ is a  sheaf. 
    \item The functor $g_{\crys\ast}$ 
    sends sheaves to sheaves, and hence restricts to a functor 
    \[g_{\crys\ast}\colon(\mc X'/A')_\crys^\sim\to (\mc X/A)_\crys^\sim.\] 
\end{enumerate}
\end{lem}
\begin{proof}
(1) This follows from the fact that the \'etale topology on schemes is subcanonical, together with the fact that $\mc X$ and $\mc X'$ are stacks.  

\noindent
(2) 
Let $\mc F$ be a sheaf on $(\mc X'/A')_\crys$. By adjunction, for every object $(U,T,\delta)$ of $(\mc X/A)_\crys$, there is a functorial isomorphism 
\[
g_{\crys\ast}\mc F\bigl((U,T,\delta)\bigr)\cong {\rm Hom}(g_{\crys}^{-1}(U,T,\delta),\mc F). 
\]
Therefore, to prove that $g_{\crys\ast}\mc F$ is a sheaf, it suffices to show that for every covering family 
\[\{(U_i,T_i,\delta_i)\to (U,T,\delta)\}_{i\in J},\] the induced morphism of sheaves 
\[
\coprod_{i\in J}g_\crys^{-1}(U_i,T_i,\delta_i)\to g_\crys^{-1}(U,T,\delta)
\] 
is surjective and that, for every $i,j\in J$, the canonical morphism 
\[
g_\crys^{-1}\bigl((U_i,T_i,\delta_i)\times_{(U,T,\delta)}(U_j,T_j,\delta_j)\bigr)\to g_\crys^{-1}(U_i,T_i,\delta_i)\times_{g_\crys^{-1}(U,T,\delta)}g_\crys^{-1}(U_j,T_j,\delta_j)
\]
is an isomorphism. These assertions are verified exactly as in \cite[Proposition~5.8]{BO78}. Hence, $g_{\crys\ast}\mc F$ is a sheaf. 
\end{proof}

For every sheaf $\mc G$ on $(\mc X/A)_\crys$, let $g_\crys^{-1}\mc G$ denote the sheafification of the presheaf $\phi (\mc G)$. This defines a functor 
\[
g_\crys^{-1}\colon (\mc X/A)_\crys^\sim\to (\mc X'/A')_\crys^\sim. 
\]
By the universal property of sheafification, the functor  $g_{\crys\ast}$ is right adjoint to $g_\crys^{-1}$. 

By the same arguments as in \cite[Theorem~1.4.14, Proposition~1.4.16]{Ols07b}, we obtain the following result. 
\begin{prop}\label{prop: functoriality of crystalline topoi}
    The following statements hold. 
    \begin{enumerate}
        \item The functor $g_\crys^{-1}$ preserves finite limits. Consequently, 
        the adjoint pair $(g_\crys^{-1},g_{\crys\ast})$ defines a morphism of topoi 
\[g_\crys\colon(\mc X'/A')_\crys^\sim\to (\mc X/A)_\crys^\sim.\]  
\item Let $A''$ be a Noetherian $A'$-algebra equipped with a PD ideal $(I'',\gamma'')$ such that  $A'\to A''$ is a PD morphism. Assume that $A''$ is $I''$-adically complete and separated. Suppose further that we are given a commutative diagram 
\[
\xymatrix{\mc X''\ar[d]\ar[r]^-{h}&\mc X'\ar[r]^-{g}\ar[d]&\mc X\ar[d]\\
\Spec(A'')\ar[r]^-h&\Spec(A')\ar[r]^-g&\Spec(A)
}
\]
where $\mc X''$ is a \DM stack over $A''/I''$. Then there is a canonical isomorphism
\[
(g\circ h)_\crys \cong g_\crys\circ h_\crys
\]
of morphisms of topoi
\[
(\mc X''/A'')_\crys^\sim
\to
(\mc X/A)_\crys^\sim .
\]
    \end{enumerate}
\end{prop}

\subsection{Crystalline cohomology}
\label{subsection: Crystalline cohomology}
We now define crystalline cohomology and study some of its basic properties.  

\begin{defn}
Let $\mc X$ be a \DM stack over $A_0$. 
\begin{enumerate}
\item 
Define a sheaf $\mc O_{\mc X/A}$ of $A$-algebras on $(\mc X/A)_\crys$ by
\[
\mc O_{\mc X/A}(U,T,\delta)\coloneqq\Gamma(T,\mc O_T).
\]
The \emph{crystalline cohomology complex} of $\mc X$ over $A$ is defined by 
\[
\RGamma_{\crys}(\mc X/A)\coloneqq\RGamma((\mc X/A)_{\crys},\mc O_{\mc X/A}).
\]
Its cohomology groups are called the \emph{crystalline cohomology groups} of $\mc X$ over $A$ and are denoted by $\H_\crys^i(\mc X/A)$. 

\item For every integer $n\geq0$, set $A_n:=A/I^{n+1}$. Define a sheaf $\cO_{\mc X/A,n}$ of $A_n$-algebras on $(\mc X/A)_\crys$ by 
\[
\cO_{\mc X/A,n}(U,T,\delta)\coloneqq \Gamma(T_n,\cO_{T_n}), 
\]
where $T_n\coloneqq T\times_{\Spec(A)}\Spec(A_n)$. We define 
\[
\RGamma_{\crys}(\mc X/A_n)\coloneqq\RGamma((\mc X/A)_{\crys},\mc O_{\mc X/A,n}). 
\]
    \end{enumerate}
\end{defn}

\begin{remark}
We record two remarks concerning the above definitions.
    \begin{enumerate}
        \item Since $\mc O_{\mc X/A}$ is a sheaf of $A$-algebras, the complex  $\RGamma_{\crys}(\mc X/A)$ is naturally an object of $\sD(A)$. Similarly,  $\RGamma_{\crys}(\mc X/A_n)$ may be regarded as an object of both $\sD(A)$ and $\sD(A_n)$. 
        \item By \Cref{prop: functoriality of crystalline topoi}, the diagram 
        \[
        \xymatrix{
\mc X\ar[d]\ar[r]^-{\rm id}&\mc X\ar[d]\\
\Spec(A_n)\ar[r]^-i&\Spec(A)
        }
        \]
induces a morphism of topoi 
\[
i_\crys\colon (\mc X/A_n)_\crys^\sim\to (\mc X/A)_\crys^\sim. 
\]
It is straightforward to check that $\cO_{\mc X/A,n}\cong i_{\crys\ast}\cO_{\mc X/A_n}$. Moreover, $i_{\crys\ast}$ is exact. 
Therefore,
\[
\RGamma((\mc X/A)_\crys,\cO_{\mc X/A,n})
\simeq
\RGamma((\mc X/A_n)_\crys,\cO_{\mc X/A_n}).
\]
Thus the complex $\RGamma_{\crys}(\mc X/A_n)$ defined above agrees with the crystalline cohomology complex of $\mc X$ over $A_n$, so the notation is unambiguous.    
\end{enumerate}
\end{remark}

For each integer $n\geq0$, the closed immersions 
\[T_n\hookrightarrow T_{n+1}\hookrightarrow T\] 
induce morphisms of sheaves of $A$-algebras \[\mc O_{\mc X/A}\to\mc O_{\mc X/A,n+1}\to \mc O_{\mc X/A,n}.\]
These morphisms give rise to a morphism 
\begin{equation}\label{equation: morphism of projective system}
  (\mc O_{\mc X/A})_{n\geq0}\to (\mc O_{\mc X/A,n})_{n\geq0}  
\end{equation}
of projective systems of sheaves, where the source is the constant system. 

\begin{prop}\label{prop: crystalline cohomology is derived limit}
Let $\mc X$ be a \DM stack over $A_0$. Then the following statements  hold. 
\begin{enumerate}
    \item The morphism 
    \[
    \mc O_{\mc X/A}\to\sR\varprojlim_{n\geq0} \mc O_{\mc X/A,n}
    \]
    induced by \eqref{equation: morphism of projective system} is a quasi-isomorphism. 

    \item The morphism in~(1) induces  an isomorphism 
    \[
    \sR\Gamma_\crys(\mc X/A)\overset{\cong}{\to} \sR\varprojlim_{n\geq0} \sR\Gamma_\crys(\mc X/A_n). 
    \]
    \item The complex $\sR\Gamma_{\crys}(\mc X/A)$ is derived $I$-complete. 
\end{enumerate}
\end{prop}
For the notion of derived completeness, we refer to \cite[\Tag{091N}]{StacksProject}. 
\begin{proof}
(1) It suffices to show that, for every object $(U,T,\delta)$ of $(\mc X/A)_\crys$, the induced morphism 
\[
\sR\Gamma((U,T,\delta),\mc O_{\mc X/A})\to \sR\Gamma\bigl((U,T,\delta),\sR\varprojlim_{n\geq0} \mc O_{\mc X/A,n}\bigr)
\]
    is a quasi-isomorphism. We have 
    \[
    \sR\Gamma\bigl((U,T,\delta),\sR\varprojlim_{n\geq0} \mc O_{\mc X/A,n}\bigr)\cong \sR\varprojlim_{n\geq0}\sR\Gamma\bigl((U,T,\delta), \mc O_{\mc X/A,n}\bigr). 
    \]
    Fix an integer $m\geq0$ such that $T$ is an $A_m$-scheme. Then for every object $(U',T',\delta')$ over $(U,T,\delta)$, the scheme $T'$ is also an $A_m$-scheme. Hence,  for every $n\geq m$, 
    the restriction of $\mc O_{\mc X/A,n}$  to the slice topos $\bigl((\mc X/A)_\crys^\sim\bigr)_{/(U,T,\delta)}$ is isomorphic to the restriction of $\mc O_{\mc X/A}$. Thus, the inverse system 
\[
\bigl(\sR\Gamma\bigl((U,T,\delta), \mc O_{\mc X/A,n}\bigr)\bigr)_{n\geq0}
\]
is eventually constant, and its derived limit is isomorphic to $\sR\Gamma\bigl((U,T,\delta), \mc O_{\mc X/A}\bigr)$. This proves~(1). 

\medskip

\noindent
(2) This follows from~(1) by applying $\sR\Gamma((\mc X/A)_\crys,-)$ and using the fact that $\sR\Gamma((\mc X/A)_\crys,-)$ commutes with derived inverse limits.

    \medskip

\noindent
(3) For each $n\geq0$, the complex $\sR\Gamma_\crys(\mc X/A_n)$ is killed by $I^{n+1}$ and is therefore derived $I$-complete. Since the full subcategory of $D(A)$ consisting of derived $I$-complete objects is stable under derived inverse limits, it follows from~(2) that 
\[
\sR\Gamma_\crys(\mc X/A)\cong \sR\varprojlim_{n\geq0} \sR\Gamma_\crys(\mc X/A_n)
\]
is derived $I$-complete. This proves the assertion. 
\end{proof}

\subsubsection{Comparison with de Rham cohomology}\label{ssec: Comparison with de Rham cohomology}

Let $\mc X$ be a \DM stack over $A_0$, and let 
\[
i\colon \mc X\hookrightarrow \mc Y
\]
be a closed immersion into a smooth \DM stack $\mc Y$ over $\Spec(A)$. In this subsection, we compute $\sR\Gamma_\crys(\mc X/A)$ in terms of the de Rham complex associated with the immersion $i$. The same result is expected to hold for a closed immersion into a formal \DM stack over $\operatorname{Spf}(A)$, but we do not pursue this level of generality here.

We first recall the notion of divided power de Rham complex. Let $R$ be a commutative ring and $S$ be an $R$-algebra together with a PD ideal $(J,\delta)$. There is an associated module of K\"ahler differentials 
\[
\Omega_{S/R,\delta}^1
\]
equipped with a universal divided power $R$-derivation $\mr d\colon S\to \Omega_{S/R,\delta}^1$. Moreover, the derivation extends to a de Rham complex 
\begin{equation}\label{equation: de Rham complex for PD rings}
    S\to \Omega_{S/R,\delta}^1\to \Omega_{S/R,\delta}^2\to\cdots. 
\end{equation}
See \cite[\Tag{07HQ}]{StacksProject} for details. 

\begin{lemmadefinition}\label{lemdef: PD de Rham complex}
Let $A$ be a commutative ring, and let $
 \mc Z\hookrightarrow \mc W
$ be a closed immersion of \DM stacks over $A$. Assume that the ideal sheaf defining this closed immersion is equipped with a PD structure $\delta$. 
Then there exists a complex of abelian sheaves on $\mc W_\et$ 
\begin{equation*}\label{equation: OW to Omega}
    0\to \mc O_{\mc W}\to \Omega_{\mc W/A,\delta}^1\to \Omega_{\mc W/A,\delta}^2\to\cdots
\end{equation*}
such that, for every \'etale morphism $\Spec(S)\to \mc W$ from an affine scheme, the complex 
\[
\Gamma(\Spec(S),\mc O_{\mc W})\to \Gamma(\Spec(S),\Omega_{\mc W/A,\delta}^1)\to \Gamma(\Spec(S),\Omega_{\mc W/A,\delta}^2)\to\cdots
\]
is canonically identified with \eqref{equation: de Rham complex for PD rings}. Moreover, each $\Omega_{\mc W/A,\delta}^i$ is a quasi-coherent sheaf. 
\end{lemmadefinition}
\begin{proof}
It suffices to show that, for every \'etale ring homomorphism $S\to S'$, the canonical morphism 
\[
\Omega_{S/R,\delta}^1\otimes_{S}S'\to \Omega_{S'/R,\delta'}^1 
\]
is an isomorphism, where $\delta'$ denotes the PD structure of $S'$ induced by $\delta$. This follows from the description of $\Omega_{S/R,\delta}^1$ in terms of the diagonal embedding \cite[\Tag{07J1}]{StacksProject}. 
\end{proof}

Let $i\colon \mc X\to \mc Y$ a closed immersion of Deligne--Mumford stacks as in the beginning of this subsection. To such $i$, the above construction of divided power de Rham complex gives us a complex of sheaves of $A$-modules $\Omega^\bullet_{\widehat{\mc D}/A,[\cdot]}$ on $\mc X_\et$ as follows. We will refer to this complex as the de Rham complex associated to the immersion $i$. 

For each $n\in \N$, let $\mc D_{n}$ denote the PD envelope of the closed immersion $\mc X\hookrightarrow \mc Y\times_{\Spec A}\Spec A_n$ over $(A_n,(I/I^{n+1},\gamma_n))$. 
Let $[\cdot]$ denote the PD structure on each $\mc D_{n}$. \Cref{lemdef: PD de Rham complex} gives a complex of abelian \'etale sheaves on $\mc D_{n}$
\begin{equation}\label{eq: PD de Rham complex Dn}
 \mc O_{\mc D_n}\to \Omega^1_{\mc D_n/A,[\cdot]}\to \cdots.    
\end{equation}
Note that $\mc X\hookrightarrow \mc D_n$ is a nil-immersion. Hence, there is a canonical equivalence $\mc X_\et^\sim\cong \mc D_{n,\et}^\sim$. Via this equivalence, we identify $\Omega^j_{\mc D_n/A,[\cdot]}$ with a sheaf on $\mc X_\et$, for which we write again $\Omega^j_{\mc D_n/A,[\cdot]}$ by abuse of notation. We then define 
\[
\Omega_{\widehat{\mc D}/A,[\cdot]}^j\coloneqq \varprojlim_{n\geq0}\Omega^j_{\mc D_n/A,[\cdot]}, 
\]
and define a complex of sheaves on $\mc X_\et^\sim$
\begin{equation}\label{equation: de Rham complex of D hat}
  \mc O_{\widehat{\mc D}}\to \Omega_{\widehat{\mc D}/A,[\cdot]}^1\to \cdots  
\end{equation}
to be the inverse limit of \eqref{eq: PD de Rham complex Dn}.

We also need the following lemma. 
\begin{lem}\label{lem: Omega of PD envelopes}
Let $(A,I,\gamma)$ be a PD ring, and let $\mc Z\hookrightarrow\mc W$ be a closed immersion of \DM stacks over $A$. Let $(\mc D,[\cdot])$ denote the PD envelope of this immersion over $(A,I,\gamma)$. 
   \begin{enumerate}
       \item The canonical morphism 
       \[
       \mc O_{\mc D}\otimes_{\mc O_{\mc W}}\Omega^1_{\mc W/A} \to \Omega^1_{\mc D/A,[\cdot]}
       \]
       is an isomorphism. 
       \item Assume that $\mc W$ is smooth over $A$. Then the $\mc O_{\mc D}$-module $\Omega^1_{\mc D/A,[\cdot]}$ is locally free of finite rank. 
   \end{enumerate}
\end{lem}
\begin{proof}
    Since the assertions are \'etale local on $\mc W$, we may assume that $\mc W$ is a scheme. Then part~(1) follows from \cite[\Tag{07HW}]{StacksProject}. Part~(2) follows from part~(1) together with the corresponding statement for $\Omega_{\mc W/A}^1$.  
\end{proof}

\begin{thm}\label{thm: de Rham comparison}
Let $\mc X$ be a \DM stack over $A_0$, and let $\mc X\hookrightarrow \mc Y$ be a closed immersion into a smooth \DM stack $\mc Y$ over $\Spec(A)$. 
Then the complex \eqref{equation: de Rham complex of D hat} is canonically isomorphic to $\sR u_{\mc X/A\ast}\mc O_{\mc X/A}$ in $\sD(\mc X_{\et},A)$. 
\end{thm}

\begin{proof}
  Via the closed immersion $\mc X\hookrightarrow \mc Y$, we identify \'etale sheaves on $\mc X$ with \'etale sheaves on $\mc Y$ supported on $\mc X$. Similarly, we identify $\sD(\mc X_\et,A)$ with a full subcategory of $\sD(\mc Y_\et,A)$. We show that there is a canonical isomorphism $\sR u_{\mc X/A*}\mc O_{\mc X/A}\simeq\Omega^\bullet_{\widehat{\mc D}/A,[\cdot]}$ in $\sD(\mc Y_\et,A)$. 

    We first represent $\sR u_{\mc X/A*}\mc O_{\mc X/A}$ as follows. We define a cosimplicial diagram $(\mc O_{D(n)/A})_{n\in \Delta}$ of sheaves on $\mc Y_\et$ by sending $Y\in \mc Y_\et$ to $\mc O(D_Y(n))$ for each $n\in \Delta$. Then the complex $\Tot_{n\in\Delta}\mc O_{D(n)/A,[\cdot]}$ represents $\sR u_{\mc X/A*}\mc O_{\mc X/A}$. In fact, taking an injective resolution $\mc O_{\mc X/A}\to \mc I^\bullet$, and letting $(\mc I^\bullet_{D(n)/A})_{n\in \Delta}$ denote the cosimplicial diagram of complexes given by sending $Y\in \mc Y_\et$ to $\mc I^\bullet(D_Y(n))$, we have quasi-isomorphisms 
    \begin{equation*}
        u_{\mc X/A*}\mc I^\bullet\to \Tot_{n\in \Delta}\mc I^\bullet_{D(n)/A}\gets \Tot_{n\in\Delta}\mc O_{D(n)/A},
    \end{equation*}
    where the first one is by cohomological descent, and the second one is by the vanishing of the cohomology of the structure sheaf for affine schemes. 
    
    We now consider the chain complex $\Tot_{n\in\Delta}\Omega^\bullet_{D(n)/A,[\cdot]}$ on $\mc Y_\et$ sending affine $Y$ \'etale over $\mc Y$ to  $\Tot_{n\in\Delta}\Omega^\bullet(D_Y(n)/A,[\cdot])$. Then the natural morphisms 
    \begin{equation*}
        \Omega^\bullet_{\widehat{\mc D}/A,[\cdot]}\gets \Tot_{n\in\Delta}\Omega^\bullet_{D(n)/A,[\cdot]} \to \Tot_{n\in\Delta}\mc O_{D(n)/A}
    \end{equation*}
    are quasi-isomorphisms, respectively by \cite[Lemmas 2.13 and 2.15]{bhatt2011crystalline}. Thus, we obtain isomorphisms $\sR u_{\mc X/A*}\mc O_{\mc X/A}\simeq \Tot_{n\in\Delta}\mc O_{D/A}\simeq \Omega^\bullet_{\widehat{\mc D}/A}$ in the derived category. 
\end{proof}

\subsubsection{Base change theorem} 
As a consequence of \Cref{thm: de Rham comparison}, 
we prove a base change theorem for $\sR\Gamma_\crys(\mc X/A)$. 

We use the notation introduced in \S\ref{sssec: Functoriality of crystalline topoi}. Let $\mc X$ be a \DM stack over $A_0$, and consider a diagram 
\[
\xymatrix{\mc X'\ar[d]\ar[r]^-g&\mc X\ar[d]\\
\Spec(A')\ar[r]^-g&\Spec(A)
}
\]
as in \S\ref{sssec: Functoriality of crystalline topoi}. 
By \Cref{prop: functoriality of crystalline topoi}(1), this diagram induces a morphism of topoi 
\[
g_\crys\colon (\mc X'/A')_\crys^\sim\to (\mc X/A)_\crys^\sim. 
\]
As in the case of crystalline sites of schemes, this morphism naturally extends to a morphism of ringed topoi 
\[
g_\crys\colon \bigl((\mc X'/A')_\crys^\sim,\mc O_{\mc X'/A'}\bigr)\to \bigl((\mc X/A)_\crys^\sim,\mc O_{\mc X/A}\bigr). 
\]
It therefore induces a morphism $\mc O_{\mc X/A}\to \sR g_{\crys\ast}\mc O_{\mc X'/A'}$ in $\sD\bigl((\mc X/A)_\crys^\sim,\mc O_{\mc X/A}\bigr)$, and hence a morphism $\sR\Gamma_\crys(\mc X/A)\to \sR\Gamma_\crys(\mc X'/A')$. 

Since $\sR\Gamma_\crys(\mc X'/A')$ is derived $I'$-complete, the morphism $\sR\Gamma_\crys(\mc X/A)\to \sR\Gamma_\crys(\mc X'/A')$ induces a morphism 
\begin{equation}\label{equation: base change map of crystalline cohomology} A'\widehat{\otimes^L_A}\sR\Gamma_\crys(\mc X/A)\to \sR\Gamma_\crys(\mc X'/A')
\end{equation}
in $\sD(A')$, where the source denotes the derived $I'$-completion of the derived tensor product. Since $A'$ is Noetherian, by \cite[\Tag{0922}]{StacksProject}, we have 
\begin{equation}\label{equation: derived completion of crystalline coh}
A'\widehat{\otimes^L_A}\sR\Gamma_\crys(\mc X/A)\cong \sR\varprojlim_{n\geq0}\bigl(A'_n\otimes_A^L\sR\Gamma_\crys(\mc X/A)\bigr).  
\end{equation}

\begin{thm}\label{thm: base change theorem for crystalline cohomology}
Assume that $\mc X\to \Spec(A_0)$ is smooth and quasi-compact, that the diagonal morphism $\mc X\to \mc X\times_{\Spec(A_0)}\mc X$ is quasi-compact and quasi-separated, and that  the natural morphism 
    \[
    \mc X'\to \mc X\times_{\Spec(A_0)}\Spec(A_0')
    \]
    is an isomorphism. Assume further that $\mc X$ admits a closed immersion into a smooth \DM stack over $A$ and that $A$ is regular of finite Krull dimension. 
Then the morphism \eqref{equation: base change map of crystalline cohomology} is an isomorphism. 
\end{thm}
\begin{proof}
By \Cref{prop: crystalline cohomology is derived limit}(2), we have 
\[
\sR\Gamma_\crys(\mc X'/A')\cong \sR\varprojlim\sR\Gamma_\crys(\mc X'/A'_n). 
\]
In view of this description and  \eqref{equation: derived completion of crystalline coh}, it suffices to show that, for each $n\geq0$, the canonical morphism 
\begin{equation}\label{equation: X/A to X'/A'}
A'_n\otimes_A^L\sR\Gamma_\crys(\mc X/A)\to \sR\Gamma_\crys(\mc X'/A'_n)
\end{equation}
is an isomorphism.

Fix a closed immersion $\mc X\to \mc Y$ into a smooth \DM stack over $A$. Since $\mc X$ is quasi-compact, we may assume that $\mc Y$ is quasi-compact. Let $\mc X'\hookrightarrow \mc Y'$ denote the base change of this immersion along $\Spec(A')\to \Spec(A)$. Set 
\[
\mc D\coloneqq \mc D_{\mc X,\gamma}(\mc Y),\qquad \mc D'\coloneqq \mc D_{\mc X',\gamma'}(\mc Y'). 
\]
By \Cref{thm: de Rham comparison}, there is a canonical isomorphism 
\begin{equation*}\label{equation: comparison with de Rham complex}
\sR\Gamma_\crys(\mc X/A)\cong \sR\Gamma(\mc X_\et, \Omega^\bullet_{\widehat{\mc D}/A,[\cdot]}), 
\end{equation*}
where $\Omega^\bullet_{\widehat{\mc D}/A,[\cdot]}$ is the de Rham complex defined in \eqref{equation: de Rham complex of D hat}. 
Similarly, for each $n\geq0$, there is an isomorphism 
\[
\sR\Gamma_\crys(\mc X'/A'_n)\cong \sR\Gamma(\mc X'_\et, \Omega^\bullet_{\mc D'_n/A'_n,[\cdot]}). 
\]

Since $\mc Y$ and $\mc Y'$ are quasi-compact, the complexes  $\Omega^\bullet_{\widehat{\mc D}/A,[\cdot]}$ and $\Omega^\bullet_{\mc D'_n/A'_n,[\cdot]}$ are bounded. It therefore suffices to show that, for every $n\geq0$ and $i\geq0$, the canonical morphism 
\begin{equation}\label{equation: A'n X X'}
    A'_n\otimes_A^L\sR\Gamma(\mc X_\et,\Omega^i_{\widehat{\mc D}/A,[\cdot]})\to \sR\Gamma(\mc X'_\et,\Omega^i_{\mc D'_n/A'_n,[\cdot]})
\end{equation}
is an isomorphism. 

Let $U\to \mc X$ be a surjective \'etale morphism from an affine scheme $U$, and let $(U(m))_{m\in\Delta}$ be the associated \v{C}ech nerve. By cohomological descent, there is a canonical isomorphism 
\[
A'_n\otimes_A^L\sR\Gamma(\mc X_\et,\Omega^i_{\widehat{\mc D}/A,[\cdot]})\cong A'_n\otimes_A^L\Tot_{m\in\Delta}\bigl( \sR\Gamma(U(m)_{\et},\Omega^i_{\widehat{\mc D}/A,[\cdot]})\bigr), 
\]
where $\operatorname{Tot}$ denotes the totalization defined in \Cref{defn: totalization}. 

Since $A$ is regular of finite Krull dimension, the $A$-module $A'_n$ has finite Tor dimension. Hence, 
\[
A'_n\otimes_A^L\Tot_{m\in\Delta}\bigl( \sR\Gamma(U(m)_{\et},\Omega^i_{\widehat{\mc D}/A,[\cdot]})\bigr)\cong \Tot_{m\in\Delta}\bigl( A'_n\otimes_A^L\sR\Gamma(U(m)_{\et},\Omega^i_{\widehat{\mc D}/A,[\cdot]})\bigr). 
\]
Let $U'\coloneqq U\times_{A_0}A'_0$ and let $(U'(m))_{m\in\Delta}$ be the \v{C}ech nerve associated with the \'etale cover $U'\to \mc X'$. Similarly, we have 
\[
\sR\Gamma(\mc X'_\et,\Omega^i_{\mc D'_n/A'_n,[\cdot]})\cong 
\Tot_{m\in\Delta}\bigl(\sR\Gamma(U'(m)_{\et},\Omega^i_{\mc D'_n/A'_n,[\cdot]})\bigr). 
\]
Consequently, to prove that \eqref{equation: A'n X X'} is an isomorphism, it suffices to prove the corresponding statement for each $U(m)$. Thus we may assume that $\mc X$ is a quasi-compact quasi-separated algebraic space. Repeating the same argument twice more, we reduce to the case where  $\mc X$ is an affine $A_0$-scheme. 

Assume now that $\mc X$ is affine. In this case, the morphism \eqref{equation: A'n X X'} is identified with the canonical morphism 
\[
A'_n\otimes_A^L\Omega^i_{\widehat{\mc D}/A,[\cdot]}\to \Omega^i_{\mc D'_n/A'_n,[\cdot]}. 
\]
We claim that this is an isomorphism. By \Cref{lem: Omega of PD envelopes}(2), the $\mc O_{\mc D}$-module $\Omega^1_{\mc D/A,[\cdot]}$ is locally free of finite rank. The claim therefore reduces to showing that the canonical morphism 
\[
A'_n\otimes_A^L\mc O_{\widehat{\mc D}}\to \mc O_{\mc D'_n}
\]
is an isomorphism. Since $A_n$ admits a flat resolution by finite free $A$-modules, we have 
\[
A_n\otimes_A^L\mc O_{\widehat{\mc D}}\cong \sR\varprojlim_{m\geq0}(A_n\otimes_A^L\mc O_{\mc D_m})=\sR\varprojlim_{m\geq0}\bigl((A_n\otimes_A^LA_m)\otimes_A^L\mc O_{\mc D}\bigr), 
\]
where the second equality follows from the flatness of $\mc D$ over $A$. 
By the Artin--Rees lemma, for every finitely generated $A$-module $M$ and every integer $i\geq1$, the pro-system $\{\operatorname{Tor}_i^A(A_m,M)\}_{m\geq0}$ is a null system. Thus, 
\[
\sR\varprojlim_{m\geq0}\bigl((A_n\otimes_A^LA_m)\otimes_A^L\mc O_{\mc D}\bigr)\cong \sR\varprojlim_{m\geq0}(A_n\otimes_A^L\mc O_{\mc D})\cong \mc O_{\mc D_n}. 
\]
Hence, 
\[
A_n'\otimes_A^L\mc O_{\widehat{\mc D}}\cong A_n'\otimes_{A_n}^L\bigl(A_n\otimes_A^L\mc O_{\widehat{\mc D}}\bigr)\cong A_n'\otimes_{A_n}^L\mc O_{\mc D_n}. 
\]
Since $\mc D_n$ is flat over $A_n$ and $A_n'\otimes_{A_n}\mc D_n\cong \mc D'_n$, the assertion follows. 
This completes the proof. 
\end{proof}

Let $k$ be a perfect field of characteristic $p>0$, and let $W(k)$ be the ring of Witt vectors. The ideal $pW(k)$ carries a unique PD structure. We may therefore apply the above results to the PD ring $(A,I)=\bigl(W(k), pW(k)\bigr)$. 
\begin{cor}\label{cor: finiteness of crystalline cohomology}
Let $\mc X$ be a smooth proper \DM stack over $k$. Assume that $\mc X$ admits a closed immersion into a smooth \DM stack over $W(k)$. Then, for each integer $i\geq0$, the crystalline cohomology group 
$\H_\crys^i(\mc X/W(k))$ is a finitely generated $W(k)$-module. 
\end{cor}
Note that $\sR\Gamma_{\crys}(\mc X/W(k))$ need not be a perfect complex; see \Cref{rem: cohomology is not bounded}. For this reason, the corollary does not seem to follow directly from the derived completeness of $\sR\Gamma_{\crys}(\mc X/W(k))$ and the fact that $\sR\Gamma_{\crys}(\mc X/W(k))\otimes_{W(k)}^Lk\cong \sR\Gamma_{\dR}(\mc X/k)$ has finite-dimensional cohomology groups. We give a detailed proof below.

\begin{proof}
For each $n\geq0$, set $W(k)_n\coloneqq W(k)/p^{n+1}$. 
We first show that $\H_\crys^i(\mc X/W(k)_n)$ has finite length as a $W(k)$-module for each $n\geq0$ and $i\geq0$.  
By \Cref{thm: base change theorem for crystalline cohomology}, we have 
\begin{equation}\label{equation: crystalline cohomolgy mod pn}
    \sR\Gamma_\crys(\mc X/W(k))\otimes_{W(k)}^LW(k)_n\cong \sR\Gamma_\crys(\mc X/W(k)_n). 
\end{equation}
Since $W(k)_n$ 
 admits a finite filtration whose successive quotients are isomorphic to $k$, the complex $\sR\Gamma_\crys(\mc X/W(k)_n)$ is obtained from $\sR\Gamma_\crys(\mc X/k)$ by iterated extensions. Therefore, it suffices to prove the claim for $n=0$. 
By \Cref{thm: de Rham comparison}, we have 
\[
\sR\Gamma_\crys(\mc X/k)\cong \sR\Gamma_\dR(\mc X/k). 
\]
The finiteness of $\H_\crys^i(\mc X/W(k)_0)$ then follows from \Cref{lem finiteness of de Rham cohomology}. 


We now prove the assertion. It suffices to show that $\H_\crys^i(\mc X/W(k))$ is $p$-adically complete and separated, and that $\H_\crys^i(\mc X/W(k))\otimes_{W(k)}k$ is of finite length. 

For each integer $n\geq0$, the isomorphism \eqref{equation: crystalline cohomolgy mod pn} induces a short exact sequence 
\begin{equation}\label{equation: H mod pn to H Wn}
0\to \H_\crys^i(\mc X/W(k))\otimes_{W(k)}W(k)_n\to \H_\crys^i(\mc X/W(k)_n)\to \operatorname{Tor}_1^{W(k)}\bigl(\H_\crys^{i+1}(\mc X/W(k)),W(k)_n\bigr)\to0. 
\end{equation}
Since the middle term is of finite length, the same holds for $\H_\crys^i(\mc X/W(k))\otimes_{W(k)}W(k)_n$. In particular, $\H_\crys^i(\mc X/W(k))\otimes_{W(k)}k$ is of finite length.

Let $\widehat{\H_\crys^i(\mc X/W(k))}$ denote the $p$-adic completion of $\H_\crys^i(\mc X/W(k))$. 
It remains to show that the canonical morphism 
\[
{\H_\crys^i(\mc X/W(k))}\to \widehat{\H_\crys^i(\mc X/W(k))}
\]
is an isomorphism. 
Passing to the inverse limit of \eqref{equation: H mod pn to H Wn} over $n$, we obtain an injection 
\begin{equation*}\label{equation: completion to limit}
    \widehat{\H_\crys^i(\mc X/W(k))}\to\varprojlim_{n\geq0}\H_\crys^i(\mc X/W(k)_n). 
\end{equation*}
 Hence, it suffices to show that the composite 
\[
{\H_\crys^i(\mc X/W(k))}\to \widehat{\H_\crys^i(\mc X/W(k))}\to \varprojlim_{n\geq0}\H_\crys^i(\mc X/W(k)_n)
\]
is an isomorphism. By \Cref{prop: crystalline cohomology is derived limit}(2), we have 
\[
\sR\Gamma_\crys(\mc X/W(k))\cong \sR\varprojlim_{n\geq0}\sR\Gamma_\crys(\mc X/W(k)_n). 
\]
On the other hand, we know that every cohomology group of $\sR\Gamma_\crys(\mc X/W(k)_n)$ has finite length. Therefore, the induced morphism 
\[
\H_\crys^i(\mc X/W(k))\to \varprojlim_{n\geq0}\H_\crys^i(\mc X/W(k)_n)
\]
is an isomorphism. This completes the proof. 
\end{proof}

\section{Rigid cohomology of Deligne--Mumford stacks}\label{sec: rigid}
We introduce rigid cohomology for Deligne--Mumford stacks via \'etale descent and prove that it compares to crystalline cohomology for smooth proper Deligne--Mumford stacks under the assumption that the Deligne--Mumford stack admits an embedding into a proper Deligne--Mumford stack over the ring of Witt vectors that is smooth on a neighborhood of the image. 
The comparison isomorphism is given as the composite of two comparison isomorphisms. 
The first one, given in \S \ref{ss comparison w crystalline}, is between crystalline cohomology and Berthelot rigid cohomology, extended, in \S \ref{ss Berthelots defn for DM stacks}, to Deligne--Mumford stacks. In a sense, Berthelot's definition is made so that this comparison comes naturally. 
The second comparison isomorphism is between the two definitions of rigid cohomology, which is given in \S\ref{ss: etale descent}, relying on the comparison of the two definitions in the scheme case, recalled in \S\ref{ss comparison with Berthelots}. The isomorphism constructed in this way can be seen to agree with the natural functorial map from rigid cohomology to crystalline cohomology, which exists on all smooth Deligne--Mumford stacks. In particular, we obtain the Frobenius-equivariance of the comparison isomorphism.

\subsectionnotoc{A remark on limits in $\infty$-categories}
We occasionally use the language of $\infty$-categories as in \cite{lurie2009higher} for the purpose of efficiently presenting homological algebra. Especially, it is convenient for the introduction of rigid cohomology together with its functoriality and its Frobenius structure, as done in \S \ref{ss defn rigid coh}. We also use the formalism of limits in $\infty$-categories to efficiently state descent properties. 

However, the reader is not required to be familiar with the language of $\infty$-categories to read this section except for \S \ref{ss defn rigid coh}. In the other subsections, the usage of $\infty$-categories is purely symbolical in the sense that the limits in $\infty$-categories that we explicitly use can be computed as in \Cref{limit of cosimplicial diagram is totalization} below. 

Let $\mc A$ be a Grothendieck abelian category. Let $\mr{Ch}^+(\mc A)$ denote the category of bounded below chain complexes valued in $\mc A$ and $\mc D^+(\mc A)$ denote the bounded below derived $\infty$-category as defined in \cite[\S1.3]{Lur17HA}. Recall that there is a canonical functor of $\infty$-categories $\mr{Ch}^+(\mc A)\to \mc D^+(\mc A)$. Here, and in the following, we regard a(n ordinary) category as an $\infty$-category via the nerve construction as in \cite[\S1.1]{lurie2009higher}. By abuse of notation, for an object (or more generally a diagram) in $\mr{Ch}^+(\mc A)$, we use the same notation for the image in $\mc D^+(\mc A)$ along the above functor. Moreover, for a diagram $A\colon I\to \mc D^+(\mc A)$ indexed by a (small) category $I$, we say that $A$ is \emph{represented} by a diagram $K\colon I\to \mr{Ch}^+(\mc A)$ if there is an equivalence $K\simeq A$ in the $\infty$-category of diagrams $\mc D^+(\mc A)^I$. 

\begin{lem}\label{limit of cosimplicial diagram is totalization}
    Let $\mc A$ be a Grothendieck abelian category and $(K(n)^\bullet)_{n\in\Delta}$ be a cosimplicial diagram in $\mr{Ch}^+(\mc A)$. Assume that it is uniformly bounded below, i.e., there exists an integer $a$ such that $K(n)^i=0$ for any $i<a$. Then the limit $\lim_{n\in\Delta}K(n)^\bullet$ in the $\infty$-category $\mc D^+(\mc A)$ exists and is represented by the totalization $\Tot_{n\in\Delta}K(n)^\bullet$. 
\end{lem}

In later subsections, while we state descent properties using limits of cosimplicial diagrams in derived $\infty$-categories, we always produce a representative in the ordinary category $\mr{Ch}^+(\mc A)$ in the proof. 
The reader can therefore safely take the totalization $\Tot_{n\in\Delta}K(n)^\bullet$ as a definition of the limit $\lim_{n\in\Delta}K(n)^\bullet$. 
In fact, any (small) diagram in the derived $\infty$-category can be represented by a diagram in the category of chain complexes (see for example \cite[Theorem 8.3]{CisinskiNguyen2022}). 

Although \Cref{limit of cosimplicial diagram is totalization} is a well-known standard fact, we include a proof for the reader's convenience. 

\begin{proof}
    Firstly, by \cite[Corollary 1.5.2]{Hinich2016}, the limit $\lim_{n\in\Delta}$ is represented by the homotopy limit $\sR\lim_{n\in\Delta}$ in $\mr{Ch}(\mc A)$ viewed as the model category with the model structure given in \cite[Proposition 1.3.5.3]{Lur17HA}. By the characterization of fibrant objects in this model structure, \cite[Proposition 1.3.5.6]{Lur17HA}, a fibrant replacement of $(K(n)^\bullet)_{n\in\Delta}$ in $\mr{Ch}(\mc A^\Delta)$ is nothing but an injective resolution. Thus, taking an injective resolution $(K(n)^\bullet)_{n\in\Delta}\to (I(n)^\bullet)_{n\in\Delta}$ in $\mr{Ch}^+(\mc A^\Delta)$, we obtain that the limit $\lim_{n\in\Delta}K(n)^\bullet$ in $\mc D^+(\mc A)$ is represented by the limit $\lim_{n\in\Delta}I(n)^\bullet$ in $\mr{Ch}^+(\mc A)$, i.e., the equalizer for the two arrows $I(0)^\bullet\to I(1)^\bullet$. 
    Then the claim is a consequence of the property that any injective object $J=(J(n))_{n\in\Delta}$ in $\mc A^\Delta$ gives a quasi-isomorphism $\lim_{n\in\Delta}J\to \Tot_{n\in\Delta}J(n)$. 

    The latter property can be checked as follows (cf.\ \cite[\Tag{0D76}]{StacksProject}). Let $J^\bullet$ denote the complex $\Tot_{n\in\Delta}J(n)$. We show that for every object $A$ in $\mc A$ the induced map
    \begin{equation}\label{injective objects in cosimplicals}
        \Hom_\mc A(A,\lim_\Delta J)\to \Hom_\mc A(A,J^\bullet)
    \end{equation}
    is a quasi-isomorphism. 
    For each $m\in\Delta$, let $\mr{Sing}_\bullet(\Delta^m;A)$ denote the singular complex of the simplicial set $\Delta^m$ with coefficients in $A$, namely $\mr{Sing}_n(\Delta^m;A)=A^{\oplus\Hom_\Delta([n],[m])}$ with the differentials given as usual: equivalently, it is characterized by $\Hom_\mc A(B,\mr{Sing}_\bullet(\Delta^m;A))=\mr{Sing}_\bullet(\Delta^m;\Hom_\mc A(B,A))$.  By functoriality, these complexes form a chain complex valued in $\mc A^\Delta$, which we denote by $\mr{Sing}_\bullet(\Delta^*;A)$. Note that we have isomorphisms of chain complexes
    \begin{equation*}
        \Hom_{\mc A^\Delta}(\mr{Sing}_\bullet(\Delta^*;A),J(*))\simeq\Hom_{\mr{Ab}^\Delta}(\mr{Sing}_\bullet(\Delta^*;\Z),\Hom_\mc A(A,J(*)))\simeq\Hom_\mc A(A,J^\bullet),
    \end{equation*}
    where the first isomorphism is by definition, and the second is by the Yoneda lemma via the tautological identification of $\mr{Sing}_n(\Delta^*;\Z)$, for each $n\in\N$, with the free abelian group on the cosimplicial set corepresented by $[n]$, which is functorial in maps in $\Delta^\op$. Thus, letting $\underline A$ denote the constant cosimplicial object, the map in (\ref{injective objects in cosimplicals}) is identified with the natural map $\Hom_{\mc A^\Delta}(\underline A,J)\to \Hom_{\mc A^\Delta}(\mr {Sing}_\bullet(\Delta^*;A),J)$ induced by the augmentation map $\mr{aug}\colon \mr{Sing}_\bullet(\Delta^*;A)\to \underline A$. The map $\mr{aug}$ is term-wise given as the augmentation map for the singular complex for $\Delta^m$, which is a quasi-isomorphism as $\Delta^m$ is homotopy equivalent to $\Delta^0$. Thus, the assertion follows from the injectivity of $J$. 
\end{proof}


\subsection{Definition}\label{ss defn rigid coh}
We formally introduce rigid cohomology for Deligne--Mumford stacks via \'etale descent. To this end we recall its definition for schemes as a functor valued in the derived $\infty$-category. Our main reference for this definition is \cite{Vezzani2018} (cf.\ \cite[Definition 4.40]{BindaGallauerVezzani2025}). 
The definition given here will be compared to Berthelot's original definition, extended to Deligne--Mumford stacks, in \Cref{abstract defn equals Berthlots}, which is an important ingredient of the proof of the comparison theorem, \Cref{main thm}. This subsection is presented for the sake of completeness, and the reader can alternatively take \Cref{rigid cohomology for DM stacks} as a definition and interpret \Cref{main thm} as claiming that \Cref{rigid cohomology for DM stacks} satisfies \'etale descent and compares to crystalline cohomology for smooth proper Deligne--Mumford stacks (\Cref{rig-crys comparison}). 

We first recall overconvergent de Rham cohomology of rigid spaces, originally introduced by Grosse-Klönne in \cite{GrosseKlonne2004}. For its definition as a functor of $\infty$-category, we follow \cite{Vezzani2018} (cf.\ \cite{LeBrasVezzani2023}). Overconvergence is the key feature of rigid cohomology as one can see already in the work of Monsky--Washnitzer \cite{MW68} and Berthelot's original definition of rigid cohomology \cite{Berthelot1986}, whose idea in fact goes back to Dwork's original proof of the rationality part of the Weil conjectures. 

\subsubsection{Overconvergent de Rham cohomology}
Let $K$ be a non-archimedean field of characteristic zero and $\mr{AffSm}^\dagger_K$ be the opposite category of smooth dagger algebras over $K$, i.e., topological $K$-algebras isomorphic to a quotient of $K\langle x_1,\ldots,x_n\rangle^\dagger$ whose completion is a smooth affinoid algebra over $K$, with $K$-algebra homomorphisms as morphisms. For a smooth affinoid dagger algebra $A$, let $\Omega^{\dagger,\bullet}_{A/K}$ denote its $K$-linear de Rham complex, as defined in \cite[Definition 7.5.11]{FresnelvanderPut2004}. 
It defines a functor from $(\mr{AffSm}^\dagger_K)^\op$ to the category of chain complexes of $K$-vector spaces $\mr{Ch}(K)$ sending $A$ to $\Omega^{\dagger,\bullet}_{A/K}$. This functor satisfies \'etale descent in the sense that, for every \'etale covering $\{U_i\to U\}_{i\in I}$ in $\mr{AffSm}^\dagger_K$, letting $(U(n))_{n\in\Delta^\op}$ denote the associated \v Cech nerve, the natural map $\Omega^{\dagger,\bullet}_{U/K}\to \Tot_{n\in \Delta}\Omega^{\dagger,\bullet}_{U(n)/K}$ is a quasi-isomorphism: this follows from the acyclicity of coherent sheaves on dagger spaces with respect to the \'etale topology, as shown for example in \cite[Proposition 2.21]{Vezzani2018}. We also note that it is $\B^{1,\dagger}$-invariant (where $\B^{1,\dagger}$ denotes the dagger unit ball $\Spa^\dagger(K\langle T\rangle^\dagger)$, with notation from \cite[\S 2]{Vezzani2018}) in the sense that for any smooth dagger $K$-algebra $A$, the natural map $\Omega^{\dagger,\bullet}_A\to \Omega^{\dagger,\bullet}_{A\langle T\rangle^\dagger}$ is a quasi-isomorphism. 

In \cite{Vezzani2018} Vezzani proves that it canonically induces a cohomology theory on smooth rigid spaces over $K$. 
Let $\mr{RigSm}_K$ denote the category of smooth adic spaces over $K$, and $\B^1$ denote the unit ball $\Spa(K\langle T\rangle,K^\circ\langle T\rangle)$. 
In the following, we refer to \cite[\S2.3]{AGV22} for the meaning of being a sheaf for a presheaf on a site valued in an $\infty$-category. 
\begin{thm}[{\cite[Theorem 4.23]{Vezzani2018}, \cite[Theorem 3.9]{LeBrasVezzani2023}}]
    There exists an \'etale sheaf $\RGamma_\dR^\dagger(-/K)$ on $\mr{RigSm}_K$ valued in the derived $\infty$-category $\mc D(K)$ that satisfies $\B^1$-invariance and comes with a commutative diagram of $\infty$-categories
    \begin{equation*}
        \xymatrix{
            (\mr{AffSm}^\dagger_K)^\op \ar[d] \ar[rd]^-{\Omega^{\dagger,\bullet}_{-/K}}
            \\ (\mr{RigSm}_K)^\op \ar[r]
            & \mc D(K).
        }
    \end{equation*}
    Moreover, the space of such $\B^1$-invariant \'etale sheaves is contractible. 
\end{thm}

We refer to the resulting functor $(\mr{RigSm}_K)^\op\to \mc D(K)$ as the overconvergent de Rham cohomology of smooth rigid spaces and denote it by $\RGamma^\dagger_\dR(-/K)$.

\subsubsection{Rigid cohomology for schemes}
Let $k$ be a perfect field of positive characteristic, $W(k)$ denote the ring of Witt vectors. From now on we take $K$ to be the field of fractions of $W(k)$. 
Consider the category $\mr{FSm}_{W(k)}$ of smooth formal schemes over $\Spf W(k)$ and the composite functor $\mr{FSm}_{W(k)}\to \mr{RigSm}_K\xrightarrow{\RGamma^\dagger_\dR(-/K)} \mc D(K)^\op$, which is an $\widehat{\A}^1$-invariant \'etale sheaf. We let $\RGamma^\dagger_\dR(-/K)$ denote this sheaf by abuse of notation. 
Then a cohomology theory on smooth varieties over $k$ is canonically induced by the nilpotent invariance property of $\A^1$-invariant cohomology theories. 
More precisely, letting $\mr{Sm}_k$ denote the category of smooth schemes over $k$, we have the following. 

\begin{thm}[{\cite[Corollaire 1.4.24]{Ayo15}, \cite[Theorem 3.1.10]{AGV22}}]\label{nilpotent invariance of motives}
    There exists an \'etale sheaf $\RGamma_\rig(-/K)$ on $\mr{Sm}_k$ that satisfies $\A^1$-invariance and comes with a commutative diagram of $\infty$-categories
    \begin{equation*}
        \xymatrix{
        (\mr{FSm}_{W(k)})^\op\ar[d]\ar[rd]^-{\RGamma_\dR^\dagger(-/K)}
        \\(\mr{Sm}_k)^\op\ar[r]
        &\mc D(K).
        }
    \end{equation*}
    Moreover, the space of such $\A^1$-invariant \'etale sheaf is contractible. 
\end{thm}

Rigid cohomology $\RGamma_\rig(-/K)$ for smooth schemes is defined to be the above obtained functor $(\mr{Sm}_k)^\op\to \mc D(K)$. 
By functoriality applied to the (relative) Frobenii, we obtain a Frobenius structure on $\RGamma_\rig(-/K)$. More precisely, recall that a $\varphi$-module over $K$ is a $K$-vector space $V$ equipped with an Frobenius-semi-linear automorphism, and that the derived $\infty$-category of $\varphi$-modules over $K$ is defined to be the equalizer of the identity functor and the Frobenius-pullback functor on $\mc D(K)$. Then $\RGamma_\rig(-/K)$ is canonically upgraded to a functor into the derived $\infty$-category of $\varphi$-modules over $K$. 

\begin{rem}
    This abstract definition can be made somewhat concrete on affine schemes. Let $X=\Spec(A)$ be a smooth affine scheme over $k$. By deformation theory, there exists a formal lift $\mf X=\Spf(\widetilde A)$ over $\Spf(W(k))$. Then the rigid cohomology of $A$ is by definition the overconvergent de Rham cohomology $\RGamma^\dagger_\dR(\mf X_K/K)$ of the rigid generic fiber of $\mf X$. 
    
    The latter rigid generic fiber can be given the structure of dagger space as follows: by \cite{Elk73} there exists an algebraic lift $\mathscr{X}$ of $X$ over $\Spec(W(k))$. Then the embedding $\mf X_K\to (\mathscr{X}_K)^\an$ equips $\mf X_K$ with the structure of an affinoid dagger space, so that the overconvergent de Rham cohomology of $\mf X_K$ can be computed as the de Rham complex attached to a smooth dagger $K$-algebra. This description is nothing but Monsky--Washnitzer's definition from \cite{MW68} (cf.\ \cite{vdP86,Kedlaya2008padic}).
\end{rem}

\subsubsection{Rigid cohomology for Deligne--Mumford stacks}
We now extend the rigid cohomology theory to Deligne--Mumford stacks via \'etale descent. Let $\mr{SmDM}_k$ denote the $(2,1)$-category of smooth Deligne--Mumford stacks over $k$, which we regard as an $\infty$-category via its Duskin nerve as in \cite[\href{https://kerodon.net/tag/009U}{Tag~009U}, \href{https://kerodon.net/tag/00AC}{Tag~00AC}]{kerodon}. 
\begin{prop}\label{etale sheafification of rigid cohomology}
    There exists an $\A^1$-invariant \'etale sheaf on $\mr{SmDM}_k$ that comes with a commutative diagram of $\infty$-categories
    \begin{equation*}
        \xymatrix{
        (\mr{Sm}_k)^\op\ar[d]\ar[rd]^{\RGamma_\rig(-/K)}
        \\ (\mr{SmDM}_k)^\op\ar[r]
        &\mc D(K).
        }
    \end{equation*}
    Moreover, the space of such $\A^1$-invariant \'etale sheaves is contractible. 
\end{prop}
\begin{proof}
    This follows from the version of \cite[Lemma C.3]{Hoy14} with sheaves valued in $\mc D(K)$, which can be verified by the same proof. 
\end{proof}

We still denote by $\RGamma_\rig(-/K)$ the resulting functor on the category of smooth Deligne--Mumford stacks. As in the case of schemes, it has a canonical Frobenius structure, so that $\RGamma_\rig(-/K)$ is upgraded to a functor valued in the derived $\infty$-category of $\varphi$-modules over $K$. 

\begin{rem}\label{etale descent description}
    Let $X$ be a smooth Deligne--Mumford stack over $k$. 
    If one takes a strictly commutative representative $\Omega^\bullet_\rig\colon (\mr{Sm}_k)^\op\to \mr{Ch}(K)$ of $\RGamma_\rig(-/K)$ whose existence is guaranteed by \cite[Theorem 8.3]{CisinskiNguyen2022} or by the construction in \cite{Vezzani2018}, the object $\RGamma_\rig(X/K)$ can be expressed as the total complex of the \v Cech cosimplicial diagram attached to any \'etale cover $\{U_i\to X\}_{i\in I}$ by schemes $U_i$. Namely, we have an equivalence $\RGamma_\rig(X/K)\simeq\Tot_{n\in \Delta}\Omega^\bullet_\rig(U(n))$, where $(U(n))_{n\in\Delta}$ denotes the \v Cech nerve attached to the \'etale cover. 
\end{rem}

We now restate our main theorem, \Cref{main thm}, in a functorial fashion. To this end, we recall a functorial comparison morphism from rigid cohomology to crystalline cohomology. More precisely, we have a morphism of \'etale sheaves 
\begin{equation*}
    \RGamma_\rig(-/K)\to \RGamma_\crys(-/W(k))[1/p]
\end{equation*}
on $\mr{Sm}_k$ valued in $\mc D(K)$ (see \Cref{crys as infinity functor} below for the definition of the target). This can be obtained, as in the proof of \cite[Proposition 6.27 (i)]{AHI}, from the natural inclusion $W^\dagger\Omega^\bullet_{X/k}\to W\Omega^\bullet_{X/k}$, where the source is the overconvergent de Rham--Witt complex from \cite{DavisLangerZink2011}. 
By the proof of \Cref{etale sheafification of rigid cohomology}, the above morphism of \'etale sheaves on $\mr{Sm}_k$ canonically induces a morphism of $\mc D(K)$-valued \'etale sheaves on $\mr{SmDM}_k$. 
\begin{rem}\label{crys as infinity functor}
    By \Cref{prop: functoriality of crystalline topoi}, we obtain a functor $\RGamma_\crys(-/W(k))\colon \mr{Sm}_k^\mr{op}\to \sD(W(k))$ valued in the derived category (in fact a functor from $\mr{Sch}_k^\op$). This can be upgraded to a functor of $\infty$-categories $\mr{Sm}_k^\op\to \mc D(W(k))$, which is in fact an \'etale sheaf on $\mr{Sm}_k$: use for example the isomorphism $\RGamma_\crys(X/W(k))\simeq\RGamma(X_\et,W\Omega^\bullet_{X/k})$, where $W\Omega^\bullet_{X/k}$ denotes the de Rham--Witt complex from \cite{illusie1979drw}, and consider, as in \cite[Remark 1.32]{ESS}, the Godement resolution of the de Rham--Witt complex on $X_\et$ to obtain a functor $\mr{Sm}^\op_k\to \mr{Ch}(W(k))$. 
\end{rem}

In the rest of the section, we will prove the following.

\begin{thm}\label{restate main thm}
    Let $k$ be a perfect field of characteristic $p>0$, $W(k)$ denote the ring of Witt vectors, and $K$ its field of fractions. 
    Let $X$ be a smooth proper Deligne--Mumford stack over $k$. 
    Assume that $X$ admits a closed immersion into a proper Deligne--Mumford stack over $W(k)$ that is smooth on a neighborhood of the image of $X$. 
    Then the above-defined morphism 
    \begin{equation*}
        \RGamma_\rig(X/K)\to \RGamma_\crys(X/W(k))[1/p]
    \end{equation*}
    is a quasi-isomorphism. 
\end{thm}

\subsection{Comparison with Berthelot's definition for schemes}\label{ss comparison with Berthelots}
In this subsection, we prove that the above definition recovers Berthelot's rigid cohomology theory on realizable schemes by passing to the derived category $\sD(K)$. Here, we recall his construction of tubes and its overconvergent de Rham complex using the language of adic spaces as in \cite{Hub94} (cf.\ \cite[\S 2.1]{LP16}). 

Let $k$ be a perfect field of positive characteristic, $W(k)$ denote the ring of Witt vectors, and $K$ the field of fractions of $W(k)$. 
We say that a scheme $X$ over $k$ is \emph{realizable} if there exists an immersion $X\to \widehat{P}$ into a proper formal scheme $\widehat{P}$ over $W(k)$ that is smooth on a neighborhood of $X$. 
\begin{const}
    Let $X$ be a $k$-scheme of finite type, $\widehat P$ a formal scheme over $\Spf W(k)$, and $X\to \widehat{P}$ an immersion over $W(k)$ such that $\widehat{P}$ is smooth on a neighborhood of $X$. 
    We will use the notation $(X,\widehat P)$ for this datum. 
    \begin{enumerate}\label{overcovergent de Rham complex}
        \item Consider the formal completion of $\widehat{P}$ along the closure of $X$, and $\widehat{P}_{/X}$ the open formal subscheme determined by the open subset $X$. We define the tube $\tube{X}_{\widehat{P}_K}$ to be the rigid generic fiber of $\widehat{P}_{/X}$, viewed as an adic space over $\Spa(K,W(k))$. 
        \item Let $\tube{X}^c_{\widehat{P}_K}$ denote the universal compactification of $\tube{X}_{\widehat{P}_K}$ over the rigid generic fiber $\widehat{P}_K$ in the sense in \cite[Definition 5.1.1, Theorem 5.1.5]{Hub96}. 
        Let $i$ denote the natural morphism of adic spaces $\tube{X}^c_{\widehat{P}_K}\to \widehat{P}_K$. 
    \end{enumerate}
\end{const}

We work with the following definition of rigid cohomology, which one can see is equivalent to Berthelot's definition (see \Cref{comparison with Berthelot's defn} below). 
\begin{defn}\label{rigid cohom for pairs of schemes}
    Let $(X,\widehat{P})$ be a pair of formal schemes with $X$ a $k$-scheme of finite type, $\widehat P$ a formal scheme adic over $\Spf W(k)$, and $X\to \widehat{P}$ an immersion over $W(k)$ such that $\widehat{P}$ is smooth on a neighborhood of $X$. We use the notation in \Cref{overcovergent de Rham complex}. 
    We define the rigid cohomology of $(X,\widehat{P})$ by 
        \begin{equation*}
            \RGamma_\rig((X,\widehat{P})/K):=\RGamma(\tube{X}^c_{\widehat{P}_K},i^{-1}\Omega^\bullet_{\widehat{P}_K}). 
        \end{equation*}
    When $\widehat{P}$ is equipped with a lift $\sigma_P\colon P\simto P$ of the absolute Frobenius, the Frobenius structure of $\RGamma_\rig((X,\widehat{P})/K)$ is defined as the morphism induced by the functoriality of tubes. 
\end{defn}

For a scheme $X$ separated of finite type over $k$, we take a compactification $X\to \ov X$, and assume that $\ov X$ admits a closed immersion into a formal scheme $\widehat{P}$ over $\Spf W(k)$. The Berthelot rigid cohomology $\RGamma_\rig^\mr{B}(X/K)$ of $X$ is defined to be the complex $\RGamma_\rig((X,\widehat{P})/K)$ viewed as an object in the derived category $\sD(K)$, for the choice of such a datum. 

\begin{rem}[Berthelot's definition]\label{comparison with Berthelot's defn}
    The above definition is equivalent to Berthelot's definition from \cite[(1.3.1)]{Ber97}. To see this, let $(X,\ov X,P)$ be as above, $j^\dagger$ denote the functor defined in \cite[\S1.2]{Ber97}, and $i'$ the natural map $\tube{X}^c_{\widehat{P}_K}\to \tube{\ov X}_{\widehat{P}_K}$. Then we have canonical isomorphisms $i'_*i^{-1}\Omega^q_{\widehat{P}_K}\simeq i'_*{i'}^{-1}\Omega^q_{\tube{\ov X}_{\widehat{P}_K}}\simeq j^\dagger\Omega^q_{\tube{\ov X}_{\widehat{P}_K}}$. Since $\tube{X}^c_{\widehat{P}_K}$ is closed in $\tube{\ov X}_{\widehat{P}_K}$, we obtain a canonical isomorphism
    \begin{equation*}
        \RGamma(\tube{X}^c_{\widehat{P}_K},i^{-1}\Omega^\bullet)\simeq\RGamma(\tube{\ov{X}}_{\widehat{P}_K},j^\dagger\Omega^\bullet).
    \end{equation*}   
    In particular, by \cite[Corollaires 1.5 and 1.7]{Ber97}, the object $\RGamma^\mr{B}_\rig(X/K)$ is independent of the choice of a compactification $\ov X$ and an immersion $\ov X\to P$. 
\end{rem}

Moreover, the functoriality of rigid cohomology is discussed in \cite[1.5]{Ber97}. For a morphism of $f\colon X\to Y$ of realizable $k$-schemes, one choose a commutative diagram of morphisms over $W(k)$
\begin{equation*}
    \xymatrix{
    X\ar[r]^f\ar[d] & Y\ar[d]
    \\ \widehat{P}\ar[r]^{\tilde{f}} & \widehat{Q}
    }
\end{equation*}
with $\widehat{P}$ and $\widehat{Q}$ proper formal schemes over $W(k)$ and smooth around the images of $X$ and $Y$ respectively, and the vertical arrows being immersions. 
Then define the map $f^*\colon \RGamma^\mr{B}_\rig(Y/K)\to \RGamma^\mr{B}_\rig(X/K)$ to be the map induced by $\tilde f_K\colon \tube{X}^c_{\widehat{P}_K}\to \tube{Y}^c_{\widehat{Q}_K}$ and pullback of overconvergent differential forms $d\tilde{f}_K\colon \tilde f_K^{-1}i_{\widehat{Q}}^{-1}\Omega^\bullet_{\widehat{Q}_K}\to i_{\widehat{P}}^{-1}\Omega^\bullet_{\widehat{P}_K}$. 
By the independence of the choice of an immersion in the definition of $\RGamma^\mr{B}_\rig$, the map $f^*$ is also independent of the choice, and hence $\RGamma^\mr{B}_\rig(-/K)$ induces a functor $(\mr{Sch}'_k)^\op\to \sD(K)$ from the category $\mr{Sch}'_k$ of realizable schemes over $k$. 

\begin{rem}\label{Berthelot rigid cohomology as a functor of infinity categories}
    On smooth quasi-projective varieties, the Berthelot rigid cohomology functor $\RGamma^\mr{B}_\rig(-/K)$ can be upgraded to a functor of $\infty$-categories valued in the derived $\infty$-category $\mc D(K)$, using the overconvergent de Rham--Witt complex of Davis--Langer--Zink \cite{DavisLangerZink2011} (cf.\ \cite{ChiarellottoTsuzuki2003}). 
\end{rem}

The definition in the previous subsection compares to Berthelot's definition as follows. Let $\mr{Sm}^\mr{qproj}_k$ denote the category of smooth quasi-projective schemes. 

\begin{prop}[{\cite[Proposition 5.12]{Vezzani2018}}]\label{infinity-defn and Berthelots}
    Let $X$ be a smooth quasi-projective $k$-scheme. Then there is a canonical functorial isomorphism $\RGamma^\mr{B}_\rig(X/K)\simeq \RGamma_\rig(X/K)$. More precisely, there is a invertible natural transformation of functors of $\infty$-categories $\mr{Sm}^\mr{qproj}_k\to \mc D(K)$ between $\RGamma_\rig(-/K)$ and (the upgrade from \Cref{Berthelot rigid cohomology as a functor of infinity categories} of) $\RGamma^\mr{B}_\rig(-/K)$. 
\end{prop}

\begin{rem}
    In \Cref{abstract defn equals Berthlots}, we prove an analogue
    of the above comparison for smooth Deligne--Mumford stacks
    over $k$ admitting an immersion into a proper Deligne--Mumford
    stack over $W(k)$ that is smooth on a neighborhood of the image.
\end{rem}

In \cite{Vezzani2018}, the assertion is reduced formally by descent to comparison on affine varieties. 
Here, for the future reference, we include a more direct and concrete way to compare these two theories, which also gives an interpretation of the role of the Berthelot tubes in the perspective of the moderne definition (see also \Cref{motivic remark on Berthelot's tube}). The following argument only proves functoriality on the level of the derived category $\sD(K)$. Although one could upgrade it to $\infty$-categorical functoriality with some effort, we do not pursue it here. 

    Let $X$ be a smooth realizable scheme over $k$ and fix an immersion $X\to \widehat{P}$ into a smooth formal scheme $\widehat{P}$ over $W(k)$ (not necessarily assumed proper until the end of \Cref{Berthelot tube as a motive} below). 
    We regard $\widehat{P}_{/X}$ as a presheaf on $\mr{FSm}_{W(k)}$ by sending $\mf Y$ in $\mr{FSm}_{W(k)}$ to $\Hom_{W(k)}(\mf Y,\widehat{P}_{/X})$, the set of morphisms of formal schemes over $W(k)$. 
    \begin{claim}\label{Berthelot tube as a motive}
        We make the following claims. 
        \begin{enumerate}
            \item We have an equivalence in $\mc D(K)$,
            \begin{equation*}
                \RGamma_\rig(\sigma^*(\widehat{P}_{/X})/K)\simeq \RGamma_\rig(X/K),
            \end{equation*}
            where $\sigma$ denotes the morphism of topoi $\mr{Sm}_k^\sim\to \mr{FSm}_{W(k)}^\sim$. 
            \item We have an equivalence in $\mc D(K)$, 
            \begin{equation*}
                \RGamma_\dR^\dagger(\eta^*(\widehat{P}_{/X})/K)\simeq \RGamma_\dR^\dagger(\tube{X}_{\widehat{P}_K}/K),
            \end{equation*}
            where $\eta$ denotes the morphism of topoi $\mr{RigSm}_K^\sim\to \mr{FSm}_{W(k)}^\sim$. 
        \end{enumerate}
    \end{claim}
    \begin{proof}
        (1) This follows by the nilpotent invariance property of $\A^1$-invariant cohomology theories, \cite[Corollaire 1.4.24]{Ayo15}, \cite[Theorem 3.1.10]{AGV22}.

        (2) By considering suitable admissible blowups of $\widehat{P}_{/X}$, we obtain a canonical map $\tube{X}_{\widehat{P}_K}\to \eta^*(\widehat{P}_{/X})$ of presheaves, and hence a canonical map $\RGamma^\dagger_\dR(\eta^*(\widehat{P}_{/X})/K)\to \RGamma^\dagger_\dR(\tube{X}_{\widehat{P}_K}/K)$. 
        As $\RGamma^\dagger_\dR$ satisfies \'etale descent, we can replace $\widehat{P}$ by (the \v Cech nerve of) an \'etale cover and $X$ by the base change. This allows us to assume that there is a formal scheme $\mf X$ over $W(k)$ with $\mf X\times_{\Spf(W(k))}\Spec(k)\simeq X$ together with an immersion $\mf X\to \widehat{P}_{/X}$ that extends $X\to \widehat{P}_{/X}$. Moreover, we may assume that it has a smooth retraction $\widehat{P}_{/X}\to \mf X$. We then obtain a commutative diagram in $\mc D(K)$,
        \begin{equation*}
            \xymatrix{
            \RGamma_\dR^\dagger(\mf X_K/K)\ar[d]\ar[rd]
            \\
            \RGamma_\dR^\dagger(\eta^*(\widehat{P}_{/X})/K)\ar[r]
            &\RGamma_\dR^\dagger(\tube{X}_{\widehat{P}_K}/K).
            }
        \end{equation*}
        The vertical arrow is an equivalence by applying the nilpotent invariance of $\RGamma^\dagger_\dR(-/K)$ to the immersion $\mf X\to \widehat{P}_{/X}$. The slant arrow is an equivalence by Berthelot's weak fibration theorem \cite[Th\'eor\`eme 1.3.2]{Berthelot1996} and the $\B^1$-invariance of $\RGamma^\dagger_\dR(-/K)$. 
    \end{proof}
    By \Cref{Berthelot tube as a motive}, we obtain a canonical equivalence $\RGamma_\rig(X/K)\simeq\RGamma^\dagger_\dR(\tube{X}_{\widehat{P}_K}/K)$. Observe that, assuming moreover that $P$ is proper, the right hand side is identified with the complex $\RGamma(\tube{X}^c_{\widehat{P}_K},i^{-1}\Omega^\bullet)$, as proved in \cite[Theorem 5.1]{GK00}. 
    We thus obtain an isomorphism $\RGamma_\rig(X/K)\simeq \RGamma_\rig^\mr{B}(X/K)$. Note that each construction given above is functorial with respect to immersions $X\to \widehat{P}$.

\begin{rem}\label{motivic remark on Berthelot's tube}
    As the above argument indicates, the equivalences in \Cref{Berthelot tube as a motive} are in fact induced by equivalences in the derived category of (mixed) motives, as in \cite{Vezzani2018,AGV22}: the motive attached to $\widehat{P}_{/X}$ is a canonical lift of the motive attached to $X$, and its generic fiber is canonically identified with the motive attached to $\tube{X}_{\widehat{P}_K}$. Moreover, the properness of $\widehat{P}$ (or $X\to \widehat{P}$ factoring through a compactification of $X$) gives the structure of a dagger space on $\tube{X}_{\widehat{P}_K}$ as discussed in \cite[Theorem 5.1]{GK00}, whose motive then gives a canonical dagger structure on the motive attached to $\tube{X}_{\widehat{P}_K}$.
\end{rem}

\subsection{Extension of Berthelot's definition to Deligne--Mumford stacks}\label{ss Berthelots defn for DM stacks}
We now extend Berthelot's definition of rigid cohomology to Deligne--Mumford stacks. It will be compared to the definition from \Cref{etale sheafification of rigid cohomology} later in \S\ref{ss: etale descent} using the comparison in the scheme case, \Cref{infinity-defn and Berthelots}, as an input. 

To extend Berthelot's definition, although one could try to generalize the notion of tubes to the context of (formal) Deligne--Mumford stacks and to make exactly the same definition, here we do not introduce such geometric objects. Instead we directly define the \'etale topoi of tubes. 

In the following, for a scheme $P$ over $W(k)$, we let $\widehat{P}$ denote its $p$-adic formal completion and $P^\rig$ the rigid generic fiber of $\widehat{P}$, viewed as an adic space over $\Spa(K,W(k))$. 
\begin{defn}
    Let $(X,P)$ be a pair of Deligne--Mumford stacks over $W(k)$ with $X$ living over $k$, together with an immersion $X\to P$ over $W(k)$. 
    We define a site $P^\rig_{\et /}$ (resp.\ $\tube{X}^c_{P^\rig,\et /}$) as follows. An object of the underlying category is a pair $(Q,U)$ of a scheme $Q$ with an \'etale morphism $Q\to P$ and an adic space $U$ with an \'etale morphism $U\to Q^\rig$ (resp.\ $U\to \tube{X\times_PQ}^c_{Q^\rig}$). A morphism $(Q',U')\to (Q,U)$ is a pair $(f,g)$ of a morphism $f\colon Q'\to Q$ over $P$ and a morphism $g\colon U'\to U$ over the morphism $(Q')^\rig\to Q^\rig$. The topology is generated by the coverings $\{(Q_i,U_i)\to (Q,U)\}_{i\in I}$ such that $\{U_i\to U\}_{i\in I}$ is an \'etale cover of the adic space $U$ (these coverings form a pretopology in the sense in \cite[II, D\'efinition 1.3]{SGA4-1}).
\end{defn}
When $P$ is a scheme, the functors $P^\rig_\et\to P^\rig_{\et /};U\mapsto (P,U)$ and $P^\rig_{\et /}\to P^\rig_\et;(Q,U)\mapsto U$ induce an equivalence of topoi $(P^\rig_\et)^\sim\simto(P^\rig_{\et /})^\sim$. Similarly, we have an equivalence of topoi $(\tube{X}^c_{P^\rig,\et})^\sim\simto(\tube{X}^c_{P^\rig,\et /})^\sim$. 

\begin{defn}\label{rigid cohomology for DM stacks}
    Let $X$ be a Deligne--Mumford stack over $k$ and $X\to P$ be an immersion into a Deligne--Mumford stack over $W(k)$ that is smooth on a neighborhood of $X$. 
    Let $\Omega^q_{P^\rig}$ denote the sheaf on $P^\rig_\ets$ that sends $(U,Q)\in P^\rig_\ets$ to the space of differential $q$-forms $\Omega^q(U)$ on $U$, and $\Omega^\bullet_{P^\rig}$ the resulting complex on $P^\rig_\ets$. 
    Let $i$ denote the natural morphism of topoi $\tube{X}^c_{P^\rig,\ets}\to P^\rig_\ets$. 
    We define the rigid cohomology of $(X,P)$ over $K$ by 
    \begin{equation*}
        \RGamma_\rig((X,P)/K)=\RGamma(\tube{X}^c_{P^\rig,\et /},i^{-1}\Omega^\bullet_{P^\rig}). 
    \end{equation*}
\end{defn}
This definition is compatible with the one made in \Cref{rigid cohom for pairs of schemes} for schemes: when $P$ is a scheme, by the equivalence $\tube{X}^c_{P^\rig,\et}\simeq\tube{X}^c_{P^\rig,\et /}$, the only difference is the topology on $\tube{X}^c_{P^\rig}$, but it is equivalent by \'etale cohomological descent with coefficients in coherent sheaves on rigid spaces, as shown in the following lemma. 
\begin{lem}
    Let $X$ be a scheme over $k$ and $X\to P$ an immersion into a scheme over $W(k)$. 
    Then, for any coherent sheaf $\mc F$ on $P^\rig$, the cohomology of $\tube{X}^c_{P^\rig}$ with coefficients in $i^{-1}\mc F$ can be computed using the \'etale topology: more precisely, letting $\mc F_\et$ denote the sheaf on $P^\rig_\et$ sending $f\colon U\to P^\rig$ to $(f^*\mc F)(U)$, the natural map 
        \begin{equation*}
            \RGamma(\tube{X}^c_{P^\rig},i^{-1}\mc F)\to \RGamma(\tube{X}^c_{P^\rig,\et},i^{-1}\mc F_\et)
        \end{equation*}
    is a quasi-isomorphism. 
\end{lem}
\begin{proof}
    Let $\epsilon \colon ]X[^{c,\sim}_{P^\rig,\et}\to ]X[^{c,\sim}_{P^\rig,\an}$ denote the comparison morphism of topoi, i.e., the one induced by the continuous functor $\tube{X}^c_{P^\rig,\an}\to \tube{X}^c_{P^\rig,\et}$ sending $U$ to $U$. We show that the morphism $i^{-1}\mathcal F\to R\epsilon_\ast i^{-1}\mathcal F_\et$ is a quasi-isomorphism. For this, it suffices to show that, for any affinoid adic open subspace $U$ of $\tube{X}^c_{P^\rig}$, the natural map $\RGamma(U,i_U^{-1}\mc F)\to \RGamma(U_\et,i_U^{-1}\mc F_\et)$ is a quasi-isomorphism, where $i_U$ denotes the composition $U\to \tube{X}^c_{P^\rig}\overset{i}{\to}P^\rig$. 
    Note that the natural morphisms $j^\dagger\mc F=\varinjlim_{W}j_{W*}j_W^*\mc F\to \varinjlim_W\sR j_{W*}j_W^*\mc F\to i_*i^{-1}\mc F$, where $W$ runs over open neighborhoods of $U$ in $P^\rig$, are quasi-isomorphisms. 
    Recall from \cite[Proposition 3.2.5]{deJongvanderPut1996} that the cohomology of rigid spaces with coefficients in coherent sheaves can be computed also on the \'etale site. 
    We then obtain the assertion by applying this to each open neighborhood $W$ and passing to the colimit. 
\end{proof}


\subsection{Comparison with crystalline cohomology}\label{ss comparison w crystalline}
We construct a comparison isomorphism between crystalline and Berthelot rigid cohomology for smooth proper Deligne--Mumford stacks. 

\begin{prop}\label{rig-crys comparison}
    Let $X$ be a smooth separated Deligne--Mumford stack with a closed immersion $X\to P$ into a separated Deligne--Mumford stack over $W(k)$ that is smooth on a neighborhood of $X$. 
    Then there is a canonical isomorphism in the derived category
    \begin{equation*}
        \RGamma_\rig((X,P)/K)\simeq \RGamma_\crys(X/W(k))[1/p].
    \end{equation*}
    When $P$ admits a Frobenius lift, this isomorphism is equivariant with respect to the Frobenius structures on the both sides. 
\end{prop}
Note that when $X$ is proper, the left hand side is a natural extension of the theory of rigid cohomology $\RGamma_\rig(-/K)$ for $k$-varieties. 

\begin{proof}
    Note first that, by the assumption that $X\to P$ is a closed immersion, we have $\tube{X_Q}^c_{Q^\rig}=\tube{X_Q}_{Q^\rig}$ for any $Q\in P_\et$. So, in the following, we drop the superscript $c$ in the notation $\tube{X}^c_{P^\rig,\ets}$.

    We define a morphism of topoi $\mr{sp}\colon (\tube{X}_{P^\rig,\ets})^\sim\to P_\et^\sim$ as follows. Consider the functor $P_\et\to \tube{X}_{P^\rig,\ets}$ sending $Q\in P_\et$ to $(Q,\tube{X_Q}_{Q^\rig})$, where $X_Q$ denotes the fiber product $X\times_PQ$. This functor preserves fiber products and sends covers to covers,
and hence is continuous.
For a sheaf $\mc F$ on $P_\et$, let $\mr{sp}^{-1}\mc F$
denote the sheafification of the presheaf
$(Q,U)\mapsto\mc F(Q)$.
It is straightforward to check that $\mr{sp}^{-1}$ is left
adjoint to $\mr{sp}_\ast$.
Moreover, $\mr{sp}^{-1}$ is left exact, since sheafification
is left exact.
Thus, we obtain a morphism of topoi
$\mr{sp}\colon (\tube{X}_{P^\rig,\ets})^\sim\to P_\et^\sim$.

    On the other hand, recall that we have the morphism of topoi $u\colon (X/W(k))_\crys^\sim\to X_\et^\sim$ from \Cref{const morphism of topoi from crys to et}. By abuse of notation we let $u$ also denote the composition $(X/W(k))_\crys^\sim\to X_\et^\sim\to P_\et^\sim$. 
    We construct an isomorphism in the derived category $\sR\mr{sp}_*i^{-1}\Omega^\bullet_{P^\rig}\simeq \sR u_*\mc O_{X/W(k)}[1/p]$. 
    
    We first construct a concrete representative of the left hand side. Define a complex of sheaves $\Omega_\rig^\bullet$ on $P_\et$ by sending affine scheme $Q$ with an \'etale map $Q\to P$ to the complex $\Gamma(\tube{X_Q}_{Q^\rig},i^{-1}\Omega^\bullet)$ of global differential forms. By \cite[Satz 2.4.2]{Kiehl1967} (cf. the proof of \cite[Th\'eor\`eme 1.9]{Ber97}), the natural map $\Gamma(\tube{X_Q}_{Q^\rig},i^{-1}\Omega^\bullet)\to \RGamma(\tube{X_Q}_{Q^\rig},i^{-1}\Omega^\bullet)$ is a quasi-isomorphism.  Thus, the complex $\Omega^\bullet_\rig$ represents $\sR\mr{sp}_*i^{-1}\Omega^\bullet_{P^\rig}$.

    We then construct a representative of the right hand side. 
    Let $\Omega^\bullet_\crys$ denote the de Rham complex associated to the immersion $X\to P$ from (\ref{equation: de Rham complex of D hat}). 
    Then, by \Cref{thm: de Rham comparison}, it represents $\sR u_*\mc O_{X/W(k)}$. 

    
    For each \'etale morphism $Q\to P$ with $Q$ affine, we consider the map $\mr{sp}_*\Omega^\bullet_{]Q\times_PX[}\to \Omega^\bullet_{\widehat{D}_Q/W(k)}[1/p]$ constructed in \cite[(1.9.2)]{Ber97}. 
    This defines a morphism of \'etale sheaves $\Omega^{\bullet}_\rig\to \Omega^\bullet_\crys[1/p]$, which is a quasi-isomorphism: it can be checked \'etale locally but on schemes it is already checked in the proof of \cite[Corollaire 1.9]{Ber97}. 
\end{proof}

\subsection{\'Etale cohomological descent for Berthelot's rigid cohomology}\label{ss: etale descent}
In this subsection, we prove that the extension of Berthelot's rigid cohomology $\RGamma_\rig((X,P)/K)$ with $X$ smooth and $P$ proper over $W(k)$ smooth around $X$ computes the rigid cohomology $\RGamma_\rig(X/K)$ of $X$. In its proof we use the corresponding assertion for schemes, \Cref{infinity-defn and Berthelots}, as an input. 

\begin{thm}\label{abstract defn equals Berthlots}
    Let $X$ be a smooth Deligne--Mumford stack over $k$ with an  immersion $X\to P$ into a proper Deligne--Mumford over $W(k)$ that is smooth on a neighborhood of $X$. 
    Then there is a canonical quasi-isomorphism 
    \begin{equation*}
        \RGamma_\rig(X/K)\simeq \RGamma_\rig((X,P)/K). 
    \end{equation*}
    Moreover, when $P$ admits a Frobenius lift and an \'etale cover by schemes with a Frobenius lift compatible with that of $P$, the quasi-isomorphism is Frobenius-equivariant with respect to the canonical Frobenius structure on the left hand side and the one on the right hand side induced by a Frobenius lift on $P$ as above. 
\end{thm}

As the left hand side is defined by \'etale descent, this theorem identifies Berthelot's rigid cohomology as the totalization of the (strictly commutative representative of the) \v Cech cosimplicial diagram $(\RGamma_\rig(X(n)/K))_{n\in \Delta}$ (cf.\ \Cref{etale descent description}). More precisely, we will prove the following (cf.\ \Cref{limit of cosimplicial diagram is totalization}). 

\begin{prop}\label{etale cohomological descent}
    Let $X$ be a smooth Deligne--Mumford stack over $k$ with an  immersion $X\to P$ into a proper Deligne--Mumford stack over $W(k)$ that is smooth on a neighborhood of $X$. 
    Let $\{P_\alpha\to P\}_{\alpha\in I}$ be an \'etale cover by finitely many schemes $P_\alpha$. 
    Set $X_\alpha=X\times_PP_\alpha$, $X{(0)}=\coprod_{\alpha\in I}X_\alpha$ and let $X{(n)}$ denote the $(n+1)$-fold self-product of $X{(0)}$ over $X$. 
    Then there exists a canonical equivalence 
    \begin{equation*}
        \RGamma_\rig((X,P)/K)\simeq \lim_{n\in \Delta}\RGamma_\rig(X(n)/K)
    \end{equation*}
    in the derived $\infty$-category. 
    Moreover, when $P$ and $P_\alpha$ ($\alpha\in I$) admit Frobenius lifts such that the maps $P_\alpha\to P$ are Frobenius equivariant, the above equivalence is Frobenius equivariant. 
\end{prop}

Before going into the proof, let us note that this statement truly differs from the obvious \'etale descent property that follows from the definition of Berthelot's rigid cohomology, \Cref{rigid cohomology for DM stacks}: while, by definition, the natural morphism 
\begin{equation*}
    \RGamma_\rig((X,P)/K)\to \Tot_{n\in\Delta}\RGamma((X(n),P(n))/K)
\end{equation*}
is a quasi-isomorphism, the cosimplicial diagram on the right-hand side usually does not represent $(\RGamma_\rig(X(n)/K))_{n\in\Delta}$ since $P_\alpha$ (or the closures of $X_\alpha$ in $P_\alpha$) are usually not proper. 
In other words, localization along $P$ shrinks the overconvergent locus, and hence gives us unwanted cohomology. 
To keep the correct notion of overconvergence, we consider the analytification $P(n)^\an$ of the (algebraic) generic fiber of each $P(n)$, which allows us to obtain the universal compactification $\tube{X(n)}^c_{P(n)^\an}$ of $\tube{X(n)}_{P(n)^\rig}$ together with an embedding into $P(n)^\an$. With this we can make the statement more concrete by specifying a representative of the cosimplicial diagram $(\RGamma_\rig(X(n)/K))_{n\in\Delta}$. 
For future reference, we state a version with coefficients: see \S\ref{ss: variants} for some further consequences. 

\begin{prop}\label{etale descent with coefficients}
    Let the notation be as in \Cref{etale cohomological descent} and let $\mc F$ be a bounded below complex of sheaves on $\tube{X}^c_{P^\rig,\ets}$. Then the natural map $\RGamma_\rig(\tube{X}^c_{P^\rig,\ets},\mc F)\to \lim_{n\in\Delta}\RGamma(\tube{X(n)}^c_{P(n)^\an},\mc F)$ is an equivalence in $\mc D(K)$. 
\end{prop}

We will obtain \Cref{etale cohomological descent} by taking the complex of sheaves $i^{-1}\Omega^\bullet_{P^\rig}$. 
To prove \Cref{etale descent with coefficients}, we ``localize'' the statement along $P$ but without shrinking the overconvergent locus except along $P$. 
To realize this idea, we introduce the relative analytification of a scheme over $P$. 

\begin{defn}
    Let $P$ be a Deligne--Mumford stack separated of finite type over $W(k)$ and $P'\to P$ be an \'etale morphism from a scheme. 
    \begin{enumerate}
        \item We define the relative analytification $(P'/P)^\an$ as follows. When $P$ is a scheme, we define it as the fiber product $(P'_K)^\an\times_{P_K^\an}P^\rig$. In general, we define it as the subset of $(P')^\an$ consisting of those points $x\in (P')^\an$ such that the image of the corresponding point $P'(\bar\kappa(x))$ in $P(\bar\kappa(x))$ comes from a point of $P(\bar\kappa(x)^+)$, where $\bar\kappa(x)$ (resp.\ $\bar\kappa(x)^+$) denotes a separable closure of the residue field of $x$ (resp.\ the ring of integral elements of $\bar\kappa(x)$). This subset is open by \cite[Proposition 1.7.8]{Hub96} because, for an \'etale cover $Q\to P$ by a scheme, it is the image of the \'etale map $(Q'/Q)^\an\to (P')^\an$. Hence, this subset has a natural structure of an adic subspace of $(P')^\an$. 
        \item Let $X\to P$ be an immersion over $W(k)$ from a Deligne--Mumford stack $X$ over $k$, and let $X'$ denote the fiber product $X\times_PP'$. We define an adic space $\tube{X'}^c_{(P'/P)^\an}$ as the universal compactification of the tube $\tube{X'}_{(P')^\rig}$ relative to $(P'/P)^\an$. 
    \end{enumerate}
\end{defn}    

Let $i'$ denote the canonical map $\tube{X'}^c_{(P'/P)^\an}\to (P'/P)^\an$. 
Then the sheaf ${i'}^{-1}\Omega^q$ plays the role of the module of differential $q$-forms that are ``overconvergent over $P$.''
With this construction, we can formulate a local refinement of the proposition. 
\begin{prop}\label{local etale descent}
    Let $X$ be a Deligne--Mumford stack over $k$ and $X\to P$ be an immersion into a Deligne--Mumford stack over $W(k)$. Let $\mc F$ be a sheaf of abelian groups on $\tube{X}^c_{P^\rig,\et /}$. 
    Let $\{P_\alpha\to P\}_\alpha$ be an \'etale cover with each $P_\alpha$ a scheme, and the notation be as in \Cref{etale cohomological descent}. 
    Then the family of  morphisms of sites 
    \begin{equation*}
        \pi_\alpha\colon \tube{X_\alpha}^c_{(P_\alpha/P)^\an,\et}\to \tube{X}^c_{P^\rig,\et /}
    \end{equation*}
    satisfies cohomological descent with coefficients in $\mc F$. Namely, letting 
    \begin{equation*}
        \left(\pi(n)\colon \tube{X(n)}^c_{(P(n)/P)^\an,\et}\to \tube{X}^c_{P^\rig,\et /}\right)_{n\in\Delta}
    \end{equation*}
    denote the cosimplicial diagram induced by the \v Cech nerve of $P(0)=\coprod_\alpha P_\alpha\to P$, the natural map $\mc F\to\lim_{n\in\Delta}\sR\pi(n)_*\pi(n)^{-1}\mc F$ is an equivalence in the derived $\infty$-category. 
\end{prop}

\begin{proof}
    Let $\mc F\to \mc I^\bullet$ be an injective resolution and define $(K(n))_{n\in\Delta}$ to be the cosimplicial diagram $(\pi(n)_*\pi(n)^{-1}\mc I^\bullet)_{n\in\Delta}$. We claim first that this represents the diagram $(\sR\pi(n)_*\pi(n)^{-1}\mc F)_{n\in\Delta}$. Since this can be checked \'etale locally, we may assume that $P$ is an affine scheme. Put $T=\tube{X}^c_{P^\rig}$ and $Z_n=\tube{X(n)}^c_{(P(n)/P)^\an}$. For each quasi-compact quasi-separated adic space $V$ \'etale over $T$, we can approximate the map $\pi(n)\colon Z_n\times_TV\to V$ by a projective system $(V_\lambda)_\lambda$ of quasi-compact quasi-separated \'etale $T$-schemes so that we have 
    \[
    Z_n\times_TV\sim \varprojlim_\lambda V_\lambda
    \]
    in Huber's sense \cite[Definition 2.4.2]{Hub96}. 
    By continuity of \'etale cohomology \cite[Corollary 2.4.6]{Hub96}, for every $q\ge0$ and $a>0$ we obtain
\[
  H^a\bigl(Z_n\times_T V,
    (\pi(n)^{-1}\mc I^q)|_{Z_n\times_T V}\bigr)
  \cong
  \varinjlim_\lambda
  H^a(V_\lambda,\mc I^q|_{V_\lambda})
  =0.
\]
The last equality follows because restriction to an
\'etale object preserves injectives.
Since such objects $V$ form a basis of $T_\et$, this shows
that $\pi(n)^{-1}\mc I^q$ is $\pi(n)_*$-acyclic. 

    To prove that the natural map $\mc F\to \Tot_{n\in\Delta}K(n)$ is a quasi-isomorphism, we may assume that $P$ is an affine scheme. By cohomological descent for open covers of adic spaces, we may further assume that $P(0)$ is affine. 
    
    Let $W(n)$ denote the pullback of $\tube{X}^c_{P^\rig}$ along the natural map $(P(n)/P)^\an\to P^\rig$. 
    We now define a sequence of open neighborhoods $(W(n)_r)_{r>1}$ ($r\in\R$) of $\tube{X(n)}^c_{(P(n)/P)^\an}$ as follows. 
    Set $A:=\mc O(P)$ and $A(n):=\mc O(P(n))$. Fix a set of generators $h_1,\ldots,h_N$ of the $A$-algebra $A(0)$. 
    We define $W(0)_r$ to be the open subset of $W(0)$ of those points $x\in W(0)$ satisfying the inequalities $|h_i(x)|\le r$ ($i=1,\ldots,N$). 
    For $n\ge 1$, we define $W(n)_r$ to be the $(n+1)$-fold self-product of $W(0)_r$ over $P^\rig$. 
    Then, for each $n\in \N$, the sequence of open neighborhoods $(W(n)_r)_{r>1}$ approximates $\tube{X(n)}^c_{(P(n)/P)^\an}$ in the following sense. Let $j_{n,r}\colon W(n)_r\to W(n)$ be the open immersion and $i_n\colon ]X(n)[^c_{(P(n)/P)^{\mathrm{an}}}\to W(n)$ be the canonical morphism. Then the canonical morphism $\varinjlim_{r>1}j_{n,r\ast}j_{n,r}^{-1}\to i_{n\ast}i_n^{-1}$ is an isomorphism of functors. 
    
    Fix a real number $r>1$. Write $\pi_r(n)$ for the natural map $W(n)_r\to \tube{X}^c_{P^\rig}$.  
    Let $(K_r(n))_{n\in\Delta}$ denote the cosimplicial diagram $(\pi_r(n)_*\pi_r(n)^{-1}i^{-1}\mc I^\bullet)$. 
    Then as $(W(n)_r)_{n\in\Delta}$ is the \v Cech nerve of the \'etale cover $W(0)_r\to \tube{X}^c_{P^\rig}$, cohomological descent implies that the natural morphism 
    \begin{equation*}
        \mc F\to \Tot_{n\in\Delta}K_r(n)
    \end{equation*}
    is a quasi-isomorphism. We conclude the proof by taking colimit over $r>1$. 
\end{proof}

\begin{proof}[Proof of \Cref{etale descent with coefficients}]
    It suffices to show that, when $P$ is proper, we have the equality $(P')^\an=(P'/P)^\an$. But this follows from the valuative criterion of properness. 
\end{proof}

\begin{proof}[Proof of \Cref{etale cohomological descent}]
    The first assertion follows from \Cref{etale descent with coefficients} because the cosimplicial diagram $(\RGamma(\tube{X(n)}^c_{P(n)^\an},i^{-1}\Omega^\bullet_{P(n)^\an}))_{n\in\Delta}$ is identified with $(\RGamma_\rig(X(n)/K))_{n\in\Delta}$. The Frobenius equivariance follows by the functoriality of Berthelot tubes. 
\end{proof}

\begin{proof}[Proof of \Cref{restate main thm}]
    We show that the canonical morphism $\RGamma_\rig(X/K)\to\RGamma_\crys(X/W(k))[1/p]$ in the statement coincides in the derived category $\sD(K)$ with the composition 
    \begin{equation*}
        \RGamma_\rig(X/K)\simeq \RGamma_\rig((X,P)/K)\simeq\RGamma_\crys(X/W(k))[1/p]
    \end{equation*}
    of the quasi-isomorphisms obtained in \Cref{rig-crys comparison} and \Cref{abstract defn equals Berthlots}. This can be checked by the same argument as in the proof of \cite[Lemma 1]{LangerZink2015}. 
\end{proof}

\subsection{Variants}\label{ss: variants}
We have stated and proved, in \Cref{etale descent with coefficients}, a variant of the \'etale descent property with coefficients in an arbitrary complex of \'etale sheaves. This naturally leads us to a generalization of the \'etale descent property for rigid cohomology with coefficients in overconvergent isocrystals, for example. 
Although here we do not build a coefficient theory of rigid cohomology for Deligne--Mumford stacks, let us comment that any reasonable theory of coefficients would contain vector bundles with overconvergent connection on $\tube{X}_{P^\rig}$. \Cref{etale descent with coefficients} would then imply the \'etale descent property for Berthelot-style rigid cohomology with coefficients in such an object. For a modern treatment of the coefficient theory of rigid cohomology, see \cite{Qin2026}. 

Another variant is a version for rigid cohomology with support. Since we will use a consequence of this variant in our future work with Eamon Quinlan--Gallego \cite{KQGT}, we present it with some details. 

We first extend the Berthelot-style construction of rigid cohomology with support to Deligne--Mumford stacks. 

\begin{defn}\label{defn of cohomology with support}
    Let $X$ be a Deligne--Mumford stack over $k$ and $X\to P$ an immersion into a Deligne--Mumford stack over $W(k)$ that is smooth on a neighborhood of $X$, and $Y$ a closed substack of $X$. Let $U$ denote the complementary open substack. Write $j$ for the natural open immersion from the complement of $\tube{U}^c_{P^\rig}$ to $\tube{X}^c_{P^\rig}$. Define the rigid cohomology of $(X,P)$ with support on $Y$  by 
    \begin{equation*}
        \RGamma_{\rig,Y}((X,P)/K):=\RGamma(\tube{ X}^c_{P^\rig},j_!j^*i^{-1}\Omega^\bullet).
    \end{equation*}
\end{defn}

By definition, it fits in an exact triangle \begin{equation*}
        \RGamma_{\rig,Y}((X,P)/K)\to \RGamma_\rig((X,P)/K)\to \RGamma_\rig((U,P)/K)\to.
    \end{equation*}

By applying \Cref{etale descent with coefficients} to the complex $j_!j^*i^{-1}\Omega^\bullet$ (or applying it to $X$ and $U$), we obtain the following. 
\begin{cor}\label{etale descent with support}
    Let the notation be as in \Cref{etale cohomological descent} and \Cref{defn of cohomology with support}. 
    Then there exists a natural equivalence 
    \begin{equation*}
        \RGamma_{\rig,Y}((X,P)/K)\simto \lim_{n\in\Delta}\RGamma_{\rig,Y(n)}(X(n)/K)
    \end{equation*}
    in the derived $\infty$-category. 
    Moreover, when the \'etale cover $\{P_\alpha\to P\}_{\alpha}$ admits a lift of the absolute Frobenius, the equivalence is Frobenius equivariant. 
\end{cor}

Combining this with the purity of rigid cohomology with support, we obtain the following consequence on the Frobenius structure of crystalline and rigid cohomology.  

\begin{cor}\label{Restriction-to-a-dense-open-doesnt-change-the-slope-zero-part}\label{purity}
    Let $X$ be a smooth proper Deligne--Mumford stack over $k$ and $X\to P$ an immersion into a smooth  proper Deligne--Mumford stack over $W(k)$. 
    Let $Y$ be a smooth closed Deligne--Mumford substack of $X$ such that the complementary open $U$ is dense. 
    Then, for each $i\in\N$, there exists a canonical Frobenius-equivariant map 
    \begin{equation*}
        \H^i_\crys(X/W(k))[1/p]\to \H^i_\rig(U/K)
    \end{equation*}
    that induces an isomorphism on the slope zero components. 
\end{cor}

This is a consequence of the comparison isomorphism between crystalline and rigid cohomology together with the purity property for rigid cohomology (which should follow from the general theory of $\A^1$-invariant cohomology). 

\begin{proof}
With the comparison isomorphism \Cref{rig-crys comparison} in hand, the rest of the assertion is about the Frobenius structure on rigid cohomology with support.  Then the assertion of the proposition is equivalent to $\varphi-1$ acting on $\RGamma_{\rig,Y}((X,P)/K)$ by a quasi-isomorphism. 
    
    By \Cref{etale descent with support}, 
    it suffices to show that $\varphi-1$ is a quasi-isomorphism on $\RGamma_{\rig,Y(n)}(X(n)/K)$ for each $n\in \Delta$. 
    But this follows from the Frobenius equivariant isomorphisms $\H^{i-2c}_\rig(Y(n)/K)(-c)\simeq\H^i_{\rig,Y(n)}(X(n)/K)$ from \cite[Théorème 3.8]{Ber97} and \cite[Corollaire 2.1.3]{Chiarellotto-le-Stum}, where $c$ is the codimension. 
\end{proof}

\begin{rem}
    General theory should provide a Gysin isomorphism $\RGamma_\rig(Y/K)(-c)[-2c]\simeq \RGamma_{\rig,Y}(X/K)$ for Deligne-Mumford stacks. But we do not pursue it in this paper. 
\end{rem}

\bibliographystyle{alpha}
\bibliography{sample}

\end{document}